\documentclass[11pt]{article}

\usepackage{amsmath,amssymb,amsfonts,amsthm,mathtools}
\usepackage{geometry}
\usepackage{cite}
\usepackage[hidelinks]{hyperref}
\usepackage{enumitem}
\usepackage{needspace}
\usepackage[expansion=false]{microtype}

\setlist[itemize]{leftmargin=*, topsep=2pt, itemsep=1pt, parsep=0pt, partopsep=0pt}
\setlist[enumerate]{leftmargin=*, topsep=2pt, itemsep=1pt, parsep=0pt, partopsep=0pt}

\usepackage{booktabs}
\usepackage{array}

\numberwithin{equation}{section}
\allowdisplaybreaks[4]

\newtheorem{theorem}{Theorem}[section]
\newtheorem{proposition}{Proposition}[section]
\newtheorem{lemma}{Lemma}[section]

\theoremstyle{definition}

\theoremstyle{remark}
\newtheorem{remark}{Remark}[section]

\newcolumntype{L}[1]{>{\raggedright\arraybackslash}p{#1}}

\newcommand{\RR}{\mathbb{R}}
\newcommand{\Sphere}{\mathbb{S}}
\newcommand{\dd}{\,\mathrm{d}}
\newcommand{\ii}{\mathrm{i}}
\newcommand{\ee}{\mathrm{e}}
\newcommand{\norm}[1]{\left\|#1\right\|}
\newcommand{\abs}[1]{\left|#1\right|}
\newcommand{\la}{\left\langle}
\newcommand{\ra}{\right\rangle}

\newcommand{\PP}{\mathbb{P}}
\newcommand{\QQ}{\mathbb{Q}}

\title{Diffusion--wave asymptotics and optimal decay rates of solutions to the damped compressible Euler system in $\RR^3$}
\author{%
  Xiongfeng Yang\textsuperscript{a,}\thanks{Corresponding author.
    E-mail: \href{mailto:xf-yang@sjtu.edu.cn}{\texttt{xf-yang@sjtu.edu.cn}}.}%
  \qquad Zhen Yang\textsuperscript{b}\\[1.5mm]
  {\small\itshape \textsuperscript{a}School of Mathematical Sciences, CMA-Shanghai and MOE-LSC,}\\
  {\small\itshape Shanghai Jiao Tong University, Shanghai, 200240, P. R. China}\\[2mm]
  {\small\itshape \textsuperscript{b}School of Mathematical Sciences,}\\
  {\small\itshape Shanghai Jiao Tong University, Shanghai, 200240, P. R. China}%
}
\date{}
\hypersetup{
  pdftitle={Diffusion-wave asymptotics and optimal decay rates of solutions to the damped compressible Euler system in R3},
  pdfkeywords={Damped Euler equations, diffusion-wave asymptotics, optimal time decay, fundamental solutions}
}

\begin{document}
\maketitle

\begin{abstract}
The present work investigates the diffusion-wave asymptotics and optimal time-decay rates for regular small perturbations of the three-dimensional compressible Euler system with linear damping around a non-zero constant equilibrium. The fundamental solution of the linearized damped Euler system is established via the explicit representation of the associated damped wave equation and Helmholtz decomposition. Global time decay of the perturbation in Sobolev norms is derived by coupling bounds on its lower-order spatial derivatives with higher-order energy estimates. An asymptotic profile is constructed from that of the linear damped wave structure, and the
time decay of the deviation between the full perturbation and this profile is obtained in $L^p$ for all
$1<p<\infty$. Optimal decay rates are finally classified according to whether the perturbation mass is nonzero or zero.
\end{abstract}


\vspace{2mm}



\section{Introduction}

The compressible damped Euler system describes compressible flow under frictional relaxation, where a linear damping term
 $\kappa u \, (\kappa>0)$  is incorporated into the classical hydrodynamic system to represent the drag force exerted by a porous medium on moving fluid. This system has been extensively studied in both applied fluid mechanics and nonlinear PDE theory.  
 The Cauchy problem for the standard three-dimensional isentropic damped compressible Euler system reads as follows:
 \begin{equation}\label{eq:euler-damped}
\begin{cases}
\varrho_t+\nabla\!\cdot(\varrho u)=0,\qquad\qquad (t,x)\in[0,\infty)\times\RR^3\\
(\varrho u)_t+\nabla\!\cdot(\varrho u\otimes u)+\nabla p(\varrho)=-\kappa\varrho u, \\
(\varrho,u)|_{t=0}=(\varrho_0,u_0).
\end{cases}
\end{equation}
Here \(\varrho=\varrho(t,x)>0\), \(u=u(t,x)\in\RR^3\) and \(p=p(\varrho)\) are the density, velocity, and pressure of the fluid, respectively. \(\kappa>0\) is the damping coefficient, while $\varrho_0,u_0$ are given regular functions.

Damping-induced diffusion is widely studied in nonlinear hyperbolic systems. It is expected that the self-similar porous medium solutions  generically converge to the nonlinear diffusion waves, which is dictated by Darcy's law.
For the 1D damped p-system, Hsiao and Liu \cite{HsiaoLiu1992} firstly proved this convergence and the asymptotic validity of Darcy's law with an $L^{\infty}$ rate $O(t^{-\frac{1}{2}})$. Nishihara \cite{Nishihara1996} derived sharper $L^{\infty}$ rates via Green's function and energy methods. Zhao \cite{Zhao2001} established the convergence to strong nonlinear diffusion waves for a suitable class of large initial data. Zhu \cite{Zhu2003} extended Nishihara's results to weak entropy solutions. Mei \cite{Mei2010} obtained  the best asymptotic profile given by a suitably initialized solution of the associated nonlinear parabolic equation, with $L^\infty$ convergence rates $t^{-\frac{3}{2}}\log t$ and $t^{-2}\log t$ for the specific volume and velocity, respectively. For quadrant initial-boundary value problems, Jiang and  Zhu \cite{JiangZhu2009} proved diffusion wave convergence for the damped p-system, and Cui et al. \cite{CuiYinZhu2019}  extended the result to Euler equations with time-dependent damping, with rates dependent on damping exponent and velocity boundary conditions. Moreover, the high-friction (infinite damping coefficient) relaxation limit to parabolic porous medium/heat equations was established in \cite{MarcatiMilani1990,JuncaRascle2002,XuKawashima2014}.
For problems with vacuum or zero far-field density, solutions do not relax to standard diffusion waves, but the self-similar Barenblatt solution of the porous medium equation, which follows Darcy's law. Results in this regime include vacuum asymptotics \cite{HuangPan2003, HuangPan2006}  and explicit-rate/strong
$L^1$ convergence to Barenblatt profiles for finite-mass solutions \cite{HuangMarcatiPan2005, HuangPanWang2011}. Recently, Huang and Wu
\cite{HuangWu2024} justified a higher-order time-asymptotic expansion around
the diffusion wave for the one-dimensional damped Euler system.

The damped Euler model acts as a fundamental bridge linking pure hyperbolic conservation laws and parabolic diffusion dynamics. Unlike the undamped pure hyperbolic Euler system, which may develop finite-time singularities, the damped Euler system admits a global dissipation mechanism that guarantees global smooth solutions for sufficiently small initial perturbations around a certain constant state. In this framework,
we denote the perturbations of the solution to \eqref{eq:euler-damped} around the constant equilibrium \((\bar\rho,0)\), with \(\bar\rho>0\), as
\[
\rho:=\varrho-\bar\rho,\qquad m:=\varrho u,\qquad \rho_0=\varrho_0-\bar\rho,\qquad m_0=\varrho_0u_0.
\]
Assume that \(p\) is smooth near \(\bar\rho\) and set \(c^2=p'(\bar\rho)>0\). Then, \eqref{eq:euler-damped} becomes
\begin{equation}\label{eq:perturbed-euler}
\begin{cases}
\rho_t+\nabla\!\cdot m=0,\\
m_t+\kappa m+c^2\nabla\rho=\mathcal N(\rho,m),\\
(\rho,m)|_{t=0}=(\rho_0,m_0),
\end{cases}
\end{equation}
where
\[
\mathcal N(\rho,m)=-\nabla\!\cdot\left(\frac{m\otimes m}{\bar\rho+\rho}\right)
-\nabla\bigl[p(\bar\rho+\rho)-p(\bar\rho)-c^2\rho\bigr].
\]
The linearized system of \eqref{eq:perturbed-euler} is
\begin{equation}\label{eq:lin-system}
\begin{cases}
\rho_t+\nabla\!\cdot m=0,\\
m_t+\kappa m+c^2\nabla\rho=0.
\end{cases}
\end{equation}


Wang and Yang \cite{WangYang2001} first established pointwise estimates for the fundamental solution matrix of \eqref{eq:lin-system}, and subsequently obtained the decay rate $O(t^{-\frac{n}{2}(1-\frac{1}{p})})$ in  $L^p$ for all $1<p\le\infty$ of the solution for \eqref{eq:perturbed-euler} with small $L^1 \cap H^N$ data for sufficiently large $N$. Sideris, Thomases and Wang \cite{SiderisThomasesWang2003} established the same decay rate of the small three-dimensional classical solutions to \eqref{eq:perturbed-euler} in $L^2$ and $L^{\infty}$, and showed finite-time breakdown of $C^1$ solutions to \eqref{eq:perturbed-euler} for suitably large data.
Later, Wu and Wang \cite{WuWang2015} refined the analysis of the fundamental solution and derived sharper pointwise decay estimates for the perturbation when the initial data is set in  $\dot B^{-s}_{1,\infty}\times\dot B^{-s+1}_{1,\infty}$ with $s\in[0,2]$.
 Tan et al. distinguished the density and momentum decay scales and derived
time decay rates under various low-frequency and regularity assumptions in \cite{TanWu2012,TanWang2013,ChenTan2014,ChenHuangTangZhangZou2025}, and Wu, Tan and Huang \cite{WuTanHuang2013} treated the large-time behaviour
of the solution to the full three-dimensional adiabatic flow, relying on a Hodge decomposition of the linearized system to derive the $L^2$ time-decay estimates combined with energy estimates for the nonlinear problem. The aforementioned results concern only the time decay of solutions and provide no lower bound on the decay rate. Xu and Yang \cite{XuYang2021} identified the asymptotic profiles and established the faster decay rate of the errors under certain weighted data assumptions, yielding the optimal decay rate of the perturbation in $L^2$ norm.

The estimate of the linear system \eqref{eq:lin-system} is related to the following damped wave equation
$$ \rho_{tt}-c^2\Delta \rho+\kappa \rho_t=0.  $$
Matsumura \cite{Matsumura1976} initiated the study of the diffusion phenomenon for damped wave equations, proved $L^q-L^p$  decay estimates
  $O((1+t)^{-\frac{n}{2}(\frac{1}{q}-\frac{1}{p})}) (1\leq q \leq 2\leq p \leq \infty)$ for the linear scalar case with
 $\kappa=c=1$, and applied these estimates to derive the decay rate of the solution to the semilinear problem with supercritical nonlinear terms.
By analyzing the explicit solution representation through the integral formulas in \cite{CourantHilbert}, Nishihara \cite{Nishihara2003} derived $L^q-L^p$  estimates for the three-dimensional linear damped wave equation and established global existence for small solutions of the semi-linear damped wave equation in the supercritical regime. Moreover, the asymptotic profile was constructed, consisting of a damped wave and a heat flow, and  a faster decay rate of the error between the solution and this approximation was achieved. It quantifies the large-time diffusive structure of the damped wave equation. This motivates us to study the diffusion-wave asymptotics and optimal time-decay rates of \eqref{eq:perturbed-euler} using the fundamental solution matrix of the linearized system \eqref{eq:lin-system}. We derive this matrix from the explicit solution representation of the linear damped wave equation together with the Helmholtz decomposition.
 To this aim, we first give the solution operator \(S_{\kappa,c}(t)\) for the damped wave equation. That is, for a scalar smooth function \(g\), \(v(t)=S_{\kappa,c}(t)g\) solves
\begin{equation}\label{eq:Skc-def}
v_{tt}-c^2\Delta v+\kappa v_t=0,\quad\mathrm{with}\quad v|_{t=0}=0,\, v_t|_{t=0}=g.
\end{equation}
In \cite{Nishihara2003}, Nishihara presented an explicit formula for the fundamental solution of the scalar damped-wave equation \eqref{eq:Skc-def} with \(\kappa=c=1\). By the scaling \(\tau=\kappa t\), \(\eta=\kappa x/c\), and \(\sigma=\kappa s/c\), with normalized initial velocity \(h(\eta)=\kappa^{-1}g(c\eta/\kappa)\), we obtain
\begin{equation}\label{eq:CH-kc}
S_{\kappa,c}(t)g(x)
=\ee^{-\kappa t/2}\frac{1}{4\pi c^3 t}\partial_t
\int_0^{ct}\int_{\Sphere^2}
I_0\!\Big(\frac{\kappa}{2c}\sqrt{c^2t^2-s^2}\Big)\,
g(x+s\omega)\,s^2\,\dd\omega\,\dd s.
\end{equation}
Here \(I_\nu\) denotes the $\nu$-order modified Bessel function of the first kind. Similar to the discussion in \cite{Nishihara2003}, for \(t>0\) and \(1\le q\le p<\infty\), one can check the following asymptotic behavior
\begin{equation}\label{eq:DWck}
\|S_{\kappa,c}(t)g-\kappa^{-1}P_{\kappa,c}(t)g
-\ee^{-\frac{\kappa}{2}t}\mathcal W_c(t)g\|_{L^{p}(\RR^3)} \leq C t^{-\frac{3}{2}(\frac{1}{q}-\frac{1}{p})-1}\|g\|_{L^q(\RR^3)},
\end{equation}
 where \(P_{\kappa,c}(t)g\) and \(\mathcal W_c(t)g\) solve the heat equation and the wave equation, respectively, as follows
\begin{equation}\label{eq:euler-heat-profile}
\begin{cases}
w_t-\frac{c^2}{\kappa}\Delta w=0,\\
w|_{t=0}=g,
\end{cases} \qquad
\begin{cases}
w_{tt}-c^2\Delta w=0,\\
w(0)=0,~~ w_t(0)=g.
\end{cases}
\end{equation}

Let $G(t,x)$ be the fundamental solution of \eqref{eq:lin-system}, that is, $G(t) *\binom{\rho_0}{m_0}$ satisfies \eqref{eq:lin-system} with $( \rho,  m )|_{t=0} = ( \rho_0, m_0)$ where $*$ is the convolution corresponding to spatial variable $x\in \RR^3$. Equations \eqref{eq:rho-repr-Skc} and \eqref{eq:m-repr} give
\begin{align}\label{eq:intro-rho-repr-Skc}
G(t) *\binom{\rho_0}{m_0}=\left(\begin{array}{c}
 S_{\kappa,c}(t)(\kappa\rho_0-\nabla\!\cdot m_0)
+\partial_tS_{\kappa,c}(t)\rho_0\\[2mm]
 \ee^{-\kappa t}\PP m_0-c^2\nabla S_{\kappa,c}(t)\rho_0
+\partial_tS_{\kappa,c}(t)\QQ m_0\end{array}\right).
\end{align}
Here \(\QQ:=\nabla\Delta^{-1}\operatorname{div}\) and \(\PP:=I-\QQ\) are the Helmholtz projections  onto potential vector fields and divergence-free vector fields, respectively.
By Duhamel's principle, for all $t\geq 0$, the solution of \eqref{eq:perturbed-euler} is formulated as
\begin{eqnarray}\label{Thesolutionexpression}
\begin{aligned}
\binom{\rho(t)}{m(t)}
= \, & G(t)*\binom{\rho_0}{m_0}
+\int_0^tG(t-\tau)*\binom{0}{\mathcal N(\rho,m)(\tau)}\,\dd\tau
=:\binom{\rho^{\mathrm L}(t)}{m^{\mathrm L}(t)}
+\binom{\rho^{\mathrm{NL}}(t)}{m^{\mathrm{NL}}(t)}.
\end{aligned}
\end{eqnarray}

To estimate the solution, we use \eqref{eq:intro-rho-repr-Skc} together with the bounds for \(S_{\kappa,c}\) and its derivatives in Proposition~\ref{prop:scalar-estimates-pge2}. The proof uses estimates for the Bessel kernels.
 Less regularity of the initial data is required to obtain the estimates of $S_{\kappa,c}$, compared with those in \cite{Matsumura1976}, in the case \(2<p<\infty\), which is important to derive the time decay of the nonlinear part in \eqref{Thesolutionexpression}. We also extend the estimates of the solution operator $S_{\kappa,c}$ in $L^p$ to the case $1<p<2$. In this way, one could obtain the estimates of the difference between the solution of \eqref{eq:perturbed-euler} and the approximate profile in $L^p$ norm for all $1<p<\infty$.

Combining these linear estimates with energy estimates, we first establish the following time-decay estimates of the perturbation for \eqref{eq:perturbed-euler}.

\begin{theorem}\label{thm:global-decay}
Let \(N\ge3\) be an integer. Assume that \((\rho_0,m_0) \in (H^N\cap L^1) \times (H^N\cap L^1)^3\) such that \(\bar\rho+\rho_0\ge\bar\rho/2\) and  \(M_0:=\|(\rho_0,m_0)\|_{H^N\cap L^1}\) is sufficiently small. Then the system \eqref{eq:perturbed-euler} admits a global solution \((\rho,m)\in C\bigl([0,\infty);H^N  \bigr)\times\bigl(C\bigl([0,\infty);H^N \bigr)\bigr)^3\) satisfying, for all \(t\ge0\),
\begin{align}\label{DecayrateofPre}
\|\rho(t)\|_{L^2}
\lesssim(1+t)^{-3/4}M_0,\quad
\|m(t)\|_{H^3}+\|\nabla\rho(t)\|_{H^2}
\lesssim(1+t)^{-5/4}M_0.
\end{align}
\end{theorem}


We then show the asymptotic behavior of the solution of \eqref{eq:perturbed-euler}, which arises from that of the solution operator $S_{\kappa,c}$ in \eqref{eq:DWck} and the representation formula \eqref{eq:intro-rho-repr-Skc} for the linearized solution. To this aim, we define the heat profile \(\phi\) as
\begin{equation}\label{eq:phi-derivative-form-new}
\phi(t,x)=P_{\kappa,c}(t)\rho_0
-\kappa^{-1}\nabla\!\cdot P_{\kappa,c}(t)m_0,
\end{equation}
and the wave profiles by
\begin{equation}\label{eq:W0-kc}
\begin{aligned}
W_{\rho,\kappa,c}(t;\rho_0,m_0)
:=&\Big(\frac{\kappa}{2}+\frac{\kappa^2 t}{8}\Big)\mathcal W_c(t)\rho_0
+\partial_t\mathcal W_c(t)\rho_0-\nabla\!\cdot\mathcal W_c(t)m_0,\\
  \mathcal W^{\sharp}_{m,\kappa,c}(t;\rho_0,m_0)
:=&{}-c^2\nabla\mathcal W_c(t)\rho_0
+\Big(-\frac{\kappa}{2}+\frac{\kappa^2t}{8}+\partial_t\Big)\mathcal W_c(t)\QQ m_0
-\frac{c\kappa^2t}{8}\,\mathbf W_c(t)\rho_0,
\end{aligned}
\end{equation}
where the scalar and vector spherical means are defined as
\begin{align}\label{eq:vectorWc-def}
\mathcal W_c(t)g(x):=\frac{t}{4\pi}\int_{\Sphere^2}g(x+ct\,\omega)\,\dd\omega, \quad
\mathbf W_c(t)g(x):=\frac{t}{4\pi}\int_{\Sphere^2}\omega\,g(x+ct\,\omega)\,\dd\omega.
\end{align}

The asymptotic behavior of the solution for \eqref{eq:perturbed-euler} is established as follows.
\begin{theorem}\label{thm:nonlinear-profile-remainder}
  Suppose that the assumptions of Theorem~\ref{thm:global-decay} hold.  Let \(1<p<\infty\) and $\sigma_p=\frac{3}{2}(1-\frac{1}{p})$. Then, for all \(t>0\), the solution \((\rho,m)\) obtained above satisfies
\begin{align}
&\left\|\rho(t,\cdot)-\phi(t,\cdot)-\ee^{-\kappa t/2}W_{\rho,\kappa,c}(t;\rho_0,m_0)\right\|_{L^p}
\lesssim t^{-\sigma_p-1}M_0,
\label{eq:N5-main-rho-new}\\
& \left\|m(t,\cdot)+c^2\kappa^{-1}\nabla\phi(t,\cdot)
-\ee^{-\kappa t/2}\mathcal W^{\sharp}_{m,\kappa,c}(t;\rho_0,m_0)
-\ee^{-\kappa t}\PP m_0\right\|_{L^p}
\lesssim t^{-\sigma_p-1}M_0.
\label{eq:N5-main-m-new}
\end{align}
Moreover, the decay rate in \eqref{eq:N5-main-m-new} could be proved to be \(o(t^{-\sigma_p-1})\) as \(t\to\infty\).
\end{theorem}

 We next establish the optimal time-decay rates of the solution for \eqref{eq:perturbed-euler} based on the estimates \eqref{eq:N5-main-rho-new}--\eqref{eq:N5-main-m-new}. Similar to the discussion in \cite{XuYang2021}, the long-time behavior of solutions to the heat equation is determined by low frequencies, and modes with frequencies away from zero decay faster as
$t\rightarrow \infty$. The heat kernel of \(P_{\kappa,c}(t)\) is given by
\begin{equation}\label{eq:heat-kernel}
p_{\kappa,c}(t,x)=\Big(\frac{\kappa}{4\pi c^2t}\Big)^{3/2}
\ee^{-\frac{\kappa|x|^2}{4c^2t}},\qquad t>0.
\end{equation}
The solution operator of the heat equation can be represented as \(P_{\kappa,c}(t)g=p_{\kappa,c}(t,\cdot)*g\).

\Needspace{4\baselineskip}

The asymptotic behavior and the optimal decay rate of $(\rho,m)$ could be stated as follows.
\begin{theorem}\label{thm:optimal-decay}
Under the hypotheses of Theorem~\ref{thm:global-decay}, let \(1<p<\infty\). If \(1<p<2\), assume further that \((\rho_0,m_0)\in W^{1,p}\times(W^{1,p})^3\). Denote the total perturbation mass by \(\Theta:=\int_{\RR^3}\rho_0(x)\,\dd x\). Then the following assertions hold.

\noindent\textup{(i)} As \(t\to\infty\), the solution \((\rho,m)\) satisfies
\begin{align}\label{eq:common-m-mass-asymp}
\|\rho(t,\cdot)-\Theta p_{\kappa,c}(t,\cdot)\|_{L^p}=o(t^{-\sigma_p}),\quad
\left\|m(t,\cdot)+c^2\kappa^{-1}\Theta\nabla p_{\kappa,c}(t,\cdot)\right\|_{L^p}=o(t^{-\sigma_p-1/2}).
\end{align}

If \(\Theta\ne0\), then  it holds
\begin{equation}\label{eq:N5-nonzero-two-sided}
 \|\rho(t,\cdot)\|_{L^p} \sim  t^{-\sigma_p}\quad \mathrm{and}\quad
 \|m(t,\cdot)\|_{L^p} \sim t^{-\sigma_p-1/2} \quad\text{as }t\to\infty.
 \end{equation}
\noindent \textup{(ii)} Assume in addition that \(\rho_0\in L^{1,1}\) and set
$
b_*:=\int_{\RR^3}x\rho_0(x)\,\dd x+\kappa^{-1}\int_{\RR^3}m_0(x)\,\dd x.$
Then, as \(t\to\infty\), the solution \((\rho,m)\) satisfies
\begin{align}
&\|\rho(t,\cdot)-\Theta p_{\kappa,c}(t,\cdot)+b_*\cdot\nabla p_{\kappa,c}(t,\cdot)\|_{L^p}
=o(t^{-\sigma_p-1/2}),\label{eq:N5-vanishing-rho-first-moment-new}\\[2mm]
&\left\|m(t,\cdot)+c^2\kappa^{-1}\Theta\nabla p_{\kappa,c}(t,\cdot)
-c^2\kappa^{-1}(b_*\cdot\nabla)\nabla p_{\kappa,c}(t,\cdot)\right\|_{L^p}
=o(t^{-\sigma_p-1}).\label{eq:N5-unified-m-first-moment}
\end{align}

If \(\Theta=0\) and \(b_*\ne0\),  the solution \((\rho,m)\) satisfies
\begin{equation}\label{eq:N5-vanishing-two-sided}
\begin{aligned}
\|\rho(t)\|_{L^p} \sim  t^{-\sigma_p-1/2}\quad \mathrm{and}\quad  \|m(t)\|_{L^p} \sim t^{-\sigma_p-1}\quad {\mathrm{as}} \quad  t\to\infty.
\end{aligned}
\end{equation}

If \(\Theta=0\) and \(b_*=0\),  one has
\begin{equation}\label{eq:N5-double-vanishing-little-o}
\|\rho(t)\|_{L^p}=o(t^{-\sigma_p-1/2}),\quad \mathrm{and}\quad
\|m(t)\|_{L^p}=o(t^{-\sigma_p-1})\quad {\mathrm{as}} \quad  t\to\infty.
\end{equation}
\end{theorem}
\noindent\begin{remark}\label{rem:asymptotic-state} The expressions for $\Theta$ and $b_*$ are derived from the heat profile as follows  
\[
\begin{aligned}
\phi(t)
&=P_{\kappa,c}(t)\rho_0
-\kappa^{-1}\nabla\!\cdot P_{\kappa,c}(t)m_0=\mathcal F^{-1}\!\left[
\ee^{-\frac{c^2}{\kappa}|\xi|^2t}
\left(\widehat{\rho_0}(\xi)-\kappa^{-1}\ii\xi\cdot\widehat{m_0}(\xi)\right)
\right]\\
&=\mathcal F^{-1}\!\left[
\ee^{-\frac{c^2}{\kappa}|\xi|^2t}
\int_{\RR^3}\left(\rho_0(x)-\kappa^{-1}\ii\xi\cdot m_0(x)\right)
\ee^{-\ii x\cdot\xi}\,\dd x
\right]\\
&=\mathcal F^{-1}\!\left[
\ee^{-\frac{c^2}{\kappa}|\xi|^2t}
\int_{\RR^3}\left(\rho_0(x)(1-\ii x\cdot\xi)-\kappa^{-1}\ii\xi\cdot m_0(x)\right)\,\dd x
\right]\\
&\quad+\mathcal F^{-1}\!\left[
\ee^{-\frac{c^2}{\kappa}|\xi|^2t}\int_{\RR^3}
\left(\rho_0(x)(\ee^{-\ii x\cdot\xi}-1+\ii x\cdot\xi)
-\kappa^{-1}\ii\xi\cdot m_0(x)(\ee^{-\ii x\cdot\xi}-1)\right)\,\dd x
\right]\\
&=\Theta p_{\kappa,c}(t,\cdot)
-b_*\cdot\nabla p_{\kappa,c}(t,\cdot)+{\rm Re}.
\end{aligned}
\]
Indeed, Lemma~\ref{lem:N5-heat-first-moment} gives
\(
\|{\rm Re}\|_{L^p}=o(t^{-\sigma_p-1/2})
\)
as \(t\to\infty\) if \(\rho_0\in L^{1,1}\) and \(m_0\in(L^1)^3\). It means that $\Theta p_{\kappa,c}$ governs the decay rate of $\phi$ when \(\Theta\neq0\), while \(-b_*\cdot\nabla p_{\kappa,c}\) governs the decay rate of $\phi$ when \(\Theta=0\) and \(b_*\ne0\).
In the latter case, \eqref{eq:N5-vanishing-two-sided} gives the optimal \(L^2\)-decay rates \(t^{-5/4}\) for \(\rho\) and \(t^{-7/4}\) for \(m\), in agreement with those obtained by Tan and Wu~\cite{TanWu2012} and by Wu and Wang~\cite{WuWang2015}.
Our result thus offers another perspective on the role of the Besov spaces used in \cite{WuWang2015} for \(s=1\), namely \(\dot B^{-1}_{1,\infty}\) for \(\rho_0\) and \(\dot B^{0}_{1,\infty}\) for \(m_0\).
\end{remark}
\begingroup

\begin{remark}\label{rem:first-spatial} In the same way, one can obtain the asymptotic behavior of the spatial derivatives of \((\rho,m)\)  for \eqref{eq:perturbed-euler}. In fact, assuming the hypotheses of Theorem~\ref{thm:global-decay} hold when \(N\ge4\),  one could get
$  \|\nabla^{2}(\rho,m)(t)\|_{H^1}
 \lesssim (1+t)^{-7/4}M_0.
$
Then, we further define
\begin{align}\label{eq:derivative-wave-rho}
 W_{\rho,\kappa,c}^{(1)}
 &:=\nabla W_{\rho,\kappa,c}
 +\left(\frac{\kappa^3t}{16c}+\frac{\kappa^4t^2}{128c}\right)\mathbf W_c(t)\rho_0
 -\frac{\kappa^2t}{8c}\nabla\bigl(\mathbf W_c(t)\cdot m_0\bigr)
 -\frac{\kappa^4t^2}{128c^2}\widetilde{\mathbf W}_c(t)\cdot m_0,
\\
 \mathcal W_{m,\kappa,c}^{\sharp,(1)}
 &:=\nabla\mathcal W_{m,\kappa,c}^{\sharp}
 -\frac{\kappa^4t^2}{128}\widetilde{\mathbf W}_c(t)\rho_0
 +\left(-\frac{\kappa^3t}{16c}+\frac{\kappa^4t^2}{128c}\right)\mathbf W_c(t)(\QQ m_0),
\end{align}
where  $
 \displaystyle{ \widetilde{\mathbf W}_c(t)g:=\frac{t}{4\pi}\int_{\Sphere^2}
                 \omega\otimes\omega\,g(\cdot+ct\,\omega)\,\dd\omega.}
 $
 Thus, for all \(1<p<\infty\) and \(t>0\), the solution $(\rho,m)$ satisfies
\[
\begin{aligned}
 &\bigl\|\nabla\rho(t)-\nabla\phi(t)-\ee^{-\kappa t/2}W_{\rho,\kappa,c}^{(1)}(t)\bigr\|_{L^p}
 \lesssim t^{-\sigma_p-3/2}M_0,\\
 &\Bigl\|\nabla m(t)+\frac{c^2}{\kappa}\nabla^2\phi(t)
       -\ee^{-\kappa t/2}\mathcal W_{m,\kappa,c}^{\sharp,(1)}(t)
       -\ee^{-\kappa t}\nabla(\PP m_0)\Bigr\|_{L^p}
 \lesssim t^{-\sigma_p-3/2}M_0.
\end{aligned}
\]
Here the second estimate is actually \(o(t^{-\sigma_p-3/2})\) as \(t\to\infty\).
If \(1<p<2\), assume further that \(\rho_0\in W^{2,p}\) and \(m_0\in(W^{2,p})^3\). The explicitly damped terms in the preceding estimates then decay exponentially in \(L^p\).
Thus, the leading profiles of \((\nabla\rho, \nabla m)\) are \((\Theta\nabla p_{\kappa,c}, -\frac{c^2}{\kappa}\Theta\nabla^2p_{\kappa,c})\) when \(\Theta\ne0\). Hence, as \(t\to\infty\), it holds
\[
 \|\nabla\rho(t)\|_{L^p}\sim t^{-\sigma_p-1/2},\qquad
 \|\nabla m(t)\|_{L^p}\sim t^{-\sigma_p-1}.
\]
When \(\Theta=0\) and \(\rho_0\in L^{1,1}\), one has
\[
\begin{aligned}
 b_*\ne0:\quad &\|\nabla\rho(t)\|_{L^p}\sim t^{-\sigma_p-1},
 &\, \|\nabla m(t)\|_{L^p}&\sim t^{-\sigma_p-3/2}, \,\,\quad \mathrm{ as}\,\, t\to\infty,\\
 b_*=0:\quad &\|\nabla\rho(t)\|_{L^p}=o(t^{-\sigma_p-1}),
 &\, \|\nabla m(t)\|_{L^p}&=o(t^{-\sigma_p-3/2}), \,\, \mathrm{ as}\,\, t\to\infty.
\end{aligned}
\]
\end{remark}
\endgroup

\Needspace{5\baselineskip}

\noindent\textbf{Notation.} For \(1\le q\le p<\infty\), we set \(\sigma_{p,q}:=\frac32(\frac{1}{q}-\frac{1}{p})\) with \(\sigma_p:=\sigma_{p,1}\) and \(s_p:=3(\frac{1}{2}-\frac{1}{p})\) for \(2\le p<\infty\). For simplicity, we denote \(A\lesssim B\) when \(A\le CB\), and \(A\sim B\) when \(C^{-1}B\le A\le CB\). All small-\(o\) statements refer to the limit \(t\to\infty\). In the following, constants may depend on the fixed parameters in the system and some Lebesgue exponents, but are independent of the temporal variable. Moreover, the weighted space is defined
\[
L^{1,1}(\RR^3):=\{f\in L^1(\RR^3):(1+|\cdot|)f(\cdot)\in L^1(\RR^3)\}.
\]
Let \(\la f,g\ra=\int_{\RR^3}f\cdot g\,\dd x\) be the inner product in $L^2$.
For integers \(k\ge0\), the standard Sobolev spaces are denoted by \(W^{k,p}(\RR^3)=\{f\,|\, \partial^\alpha f \in L^p \,\mathrm{for}\, |\alpha|\leq k \} \) with \(W^{0,p}=L^p\) for all $1\leq p\leq +\infty$ and $H^k=W^{k,2}$.  
The Fourier transform and its inverse are defined as
\[
\mathcal{F}[f]= \widehat f(\xi)=\int_{\RR^3}\ee^{-\ii x\cdot\xi}f(x)\,\dd x,
\qquad
f(x)=\mathcal{F}^{-1}[\hat{f}]=\frac1{(2\pi)^3}\int_{\RR^3}\ee^{\ii x\cdot\xi}\widehat f(\xi)\,\dd\xi.
\]
For \(0\leq s\in \RR\),  the inhomogeneous Sobolev space \(H^s(\RR^3)\) is equipped with the norm
\[
\|f\|_{H^s}^2= \int_{\RR^3}(1+|\xi|^2)^s|\widehat f(\xi)|^2\dd\xi.
\]
For each integer \(k\ge0\), \(\|f\|_{H^k}^2\sim\sum_{|\alpha|\le k}\|\partial^\alpha f\|_{L^2}^2\).
We write \(\nabla^k f\) for the tensor of all spatial derivatives of \(f\) of order \(k\), with \(\nabla^0 f=f\). For vectors and tensors, \(|\cdot|\) denotes the Euclidean norm of the array of components. \\


\noindent\textbf{Organization.} Section~\ref{sec:linear} derives the solution formula \eqref{eq:intro-rho-repr-Skc} for the linearized system \eqref{eq:lin-system} and gives the estimates of the scalar solution operator $S_{\kappa,c}$ and its derivatives. Section~\ref{sec:N4} establishes the global existence and the preliminary time-decay estimates in Theorem~\ref{thm:global-decay}, using the Duhamel formulation for lower-order derivatives and energy estimates for higher-order derivatives of the solution. Then, one establishes the asymptotic estimates of the solution to \eqref{eq:perturbed-euler} to prove Theorem~\ref{thm:nonlinear-profile-remainder} in Section~\ref{sec:nonlinear-Lp}. Finally, Section~\ref{subsec:N5-optimal-decay} focuses on the asymptotic behavior of the heat profiles and gives the upper and lower bounds of the solution when time is sufficiently large in Theorem~\ref{thm:optimal-decay}. The appendix 
proves the radial kernel estimates and collects auxiliary estimates for Bessel functions and convolutions.

\section{Fundamental solution matrix of the linear damped Euler system}\label{sec:linear}


 We derive the fundamental solution matrix of \eqref{eq:lin-system} and estimate the damped-wave solution operator $S_{\kappa,c}$ and its derivatives.

\subsection{Derivation of the fundamental solution matrix for \eqref{eq:lin-system}}\label{sec:density-representation}

Let \(S_{\kappa,c}(t)\) denote the solution operator for \eqref{eq:Skc-def}. Then \(v(t)=S_{\kappa,c}(t)g\) satisfies
\[
\left\{\begin{gathered}
\partial_{tt}v+\kappa\partial_t v-c^2\Delta v=0,\\
v(0,x)=0,\quad \partial_t v(0,x)=g(x).
\end{gathered}
\right.
\]
Taking the Fourier transform on both sides gives
\[
\left\{\begin{gathered}
\partial_{tt}\widehat v+\kappa\partial_t\widehat v
+c^2|\xi|^2\widehat v=0,\\
\widehat v(0,\xi)=0,\quad \partial_t\widehat v(0,\xi)=\widehat g(\xi).
\end{gathered}
\right.
\]
The characteristic equation is $\tau^2+ \kappa \tau +c^2|\xi|^2=0 $ and its two roots are
\[
\lambda_\pm(|\xi|)= -\frac{\kappa}{2}\pm \sqrt{\frac{\kappa^2}{4}-c^2|\xi|^2}.
\]
For $|\xi|\ne\kappa/(2c)$, the general solution is
\begin{equation}\label{eq:A-B-defOperator}
\widehat v(t,\xi)= C(\xi)e^{\lambda_+ t}+D(\xi)e^{\lambda_- t}.
\end{equation}
From the initial data, it holds that $C(\xi)+D(\xi)=0$ and $\lambda_+ C(\xi) + \lambda_- D(\xi)=\widehat{g}$.  Thus, one derives
\[
\widehat v(t,\xi)=\widehat{S_{\kappa,c}g}(\xi)=B(|\xi|,t)\widehat g(\xi)\quad {\rm with}\quad B(|\xi|,t):=\frac{\ee^{\lambda_+ t}-\ee^{\lambda_- t}}{\lambda_+-\lambda_-}.
\]
At the critical frequency $|\xi|=\kappa/(2c)$, the preceding quotient is defined as $B(|\xi|,t)=t\ee^{-\kappa t/2}$.

We now derive \eqref{eq:intro-rho-repr-Skc}.
Differentiating the continuity equation in time and using the momentum equation in \eqref{eq:lin-system}, we obtain
\begin{equation}\label{eq:damped-wave-rho}
\begin{cases}
\rho^{\mathrm L}_{tt}+\kappa\rho^{\mathrm L}_t-c^2\Delta\rho^{\mathrm L}=0,\\
\rho^{\mathrm L}(0)=\rho_0,\quad \rho^{\mathrm L}_t(0)=-\nabla\!\cdot m_0.
\end{cases}
\end{equation}
Taking the Fourier transform of \eqref{eq:damped-wave-rho} gives
  \begin{equation}\label{eq:damped-wave-rhoFour}
\begin{cases}
\widehat\rho^{\mathrm L}_{tt}+\kappa\widehat\rho^{\mathrm L}_t+c^2|\xi|^2\widehat\rho^{\mathrm L}=0,\\
\widehat\rho^{\mathrm L}(0)=\widehat\rho_0,\quad \widehat\rho^{\mathrm L}_t(0)=-i \xi\cdot  \widehat m_0.
\end{cases}
\end{equation}
For $|\xi|\ne\kappa/(2c)$, the solution of \eqref{eq:damped-wave-rhoFour} has the following representation
\begin{equation}\label{eq:rho-fourier-solution}
\widehat{\rho^{\mathrm L}}(\xi,t)=A(|\xi|,t)\widehat{\rho_0}(\xi)-\ii B(|\xi|,t)\,\xi\cdot\widehat m_0(\xi),
\end{equation}
where
\begin{equation}\label{eq:A-B-def}
A(|\xi|,t):=\frac{\lambda_+\ee^{\lambda_- t}-\lambda_-\ee^{\lambda_+ t}}{\lambda_+-\lambda_-}=\partial_t B(|\xi|,t)+\kappa B(|\xi|,t).
\end{equation}
At the critical frequency $|\xi|=\kappa/(2c)$, the quotient in
\eqref{eq:A-B-def} is  defined as $
A(|\xi|,t)=\left(1+\frac{\kappa t}{2}\right)\ee^{-\kappa t/2}.$


Then, we take the Fourier transform of \eqref{eq:lin-system} to yield
\begin{equation}\label{eq:fourier-ode}
\partial_t \widehat{\rho^{\mathrm L}}+\ii\xi\cdot \widehat{m^{\mathrm L}}=0,
\qquad
\partial_t \widehat{m^{\mathrm L}}+\kappa \widehat{m^{\mathrm L}}+\ii c^2\xi\,\widehat{\rho^{\mathrm L}}=0.
\end{equation}
We set \(\mathcal{Q}(\xi):=\frac{\xi\xi^\top}{|\xi|^2}\) and \(\mathcal{P}(\xi):=I-\mathcal{Q}(\xi)\) for $\xi\neq0$ and $\mathcal Q(0)=0$ and $\mathcal P(0)=I$ when $\xi=0$. In fact, they are the Fourier symbols of the Helmholtz projections $\QQ$ and $\PP$, which are Calder\'on--Zygmund operators bounded on $L^p(\RR^3)$ for $1<p<\infty$, but not at $p=1$ or $p=\infty$.
Applying $\mathcal P(\xi)$ to \eqref{eq:fourier-ode} removes the pressure term (since $\mathcal P(\xi)\xi=0$) to yield
\[
\mathcal P(\xi)\widehat m^{\mathrm L}(\xi,t)=\ee^{-\kappa t}\mathcal P(\xi)\widehat m_0(\xi).
\]
For the potential part, the relation $\ii\xi\cdot\widehat m^{\mathrm L}=-\partial_t\widehat\rho^{\mathrm L}$ implies
\[
\mathcal Q(\xi)\widehat m^{\mathrm L}(\xi,t)=\frac{\ii\xi}{|\xi|^2}\,\partial_t\widehat\rho^{\mathrm L}(\xi,t).
\]
The definition \eqref{eq:A-B-def} also gives $\partial_t A=-c^2|\xi|^2\,B.$
Using \eqref{eq:rho-fourier-solution} and the preceding identities, we obtain
\begin{equation}\label{eq:m-solution-fourier}
\widehat{m^{\mathrm L}}(\xi,t)=\ee^{-\kappa t}\mathcal{P}(\xi)\widehat{m_0}(\xi)
-\ii c^2\xi\,B(|\xi|,t)\widehat{\rho_0}(\xi)
+\partial_t B(|\xi|,t)\mathcal{Q}(\xi)\widehat{m_0}(\xi).
\end{equation}
In conclusion, combining \eqref{eq:rho-fourier-solution} and \eqref{eq:m-solution-fourier} gives
\begin{equation}\label{eq:linear-fundamental-fourier}
\binom{\widehat\rho^{\mathrm L}(\xi,t)}{\widehat m^{\mathrm L}(\xi,t)}
=
\begin{pmatrix}
A(|\xi|,t) & -\ii B(|\xi|,t)\,\xi^\top\\[1mm]
-\ii c^2B(|\xi|,t)\,\xi & \ee^{-\kappa t}\mathcal{P}(\xi)+\partial_tB(|\xi|,t)\mathcal{Q}(\xi)
\end{pmatrix}
\binom{\widehat\rho_0(\xi)}{\widehat m_0(\xi)}.
\end{equation}
The matrix in \eqref{eq:linear-fundamental-fourier} is the Fourier transform of the fundamental solution matrix for \eqref{eq:lin-system}.

Finally, taking the inverse Fourier transform of \eqref{eq:linear-fundamental-fourier} yields, for all $t\ge0$,
\begin{align}
\label{eq:rho-repr-Skc}
&\rho^{\mathrm L}(t)=S_{\kappa,c}(t)(\kappa\rho_0-\nabla\!\cdot m_0)+\partial_t S_{\kappa,c}(t)\rho_0,\\
\label{eq:m-repr}
&m^{\mathrm L}(t)
=\ee^{-\kappa t}\PP m_0
-c^2\nabla S_{\kappa,c}(t)\rho_0
+\partial_t S_{\kappa,c}(t)\,\QQ m_0.
\end{align}
Together, \eqref{eq:rho-repr-Skc} and \eqref{eq:m-repr} give \eqref{eq:intro-rho-repr-Skc}. To estimate the linear solution, we need bounds for $S_{\kappa,c}$ and its derivatives. We give these bounds in the next subsection.

\subsection{Estimates for the solution operator of the damped-wave equation}\label{sec:Skc}

In \cite{Nishihara2003}, Nishihara presented an explicit formula for the fundamental solution of the scalar damped-wave equation when \(\kappa=c=1\). 
 For general $\kappa,c$, the solution operator $S_{\kappa,c}(t)$ is given by \eqref{eq:CH-kc}. Since $I_0'=I_1$, the chain rule gives
\[
\partial_t\!\left\{I_0\!\Big(\frac{\kappa}{2c}\sqrt{c^2t^2-s^2}\Big)\right\}
=\frac{\kappa ct}{2}\,
\frac{I_1\!\Big(\frac{\kappa}{2c}\sqrt{c^2t^2-s^2}\Big)}{\sqrt{c^2t^2-s^2}}.
\]
Applying Leibniz's rule to the integral in \eqref{eq:CH-kc} and using this identity, we can write the solution operator as
\[
\begin{aligned}
S_{\kappa,c}(t)g(x)
&=\ee^{-\kappa t/2}\frac{\,c(ct)^2 }{4\pi c^3t}
\int_{\Sphere^2}g(x+ct\omega)\,\dd\omega \\
&\quad+\ee^{-\kappa t/2}\frac{\kappa}{8\pi c^2}
\int_0^{ct}\int_{\Sphere^2}
\frac{I_1\!\Big(\frac{\kappa}{2c}\sqrt{c^2t^2-s^2}\Big)}{\sqrt{c^2t^2-s^2}}
g(x+s\omega)\,s^2\,\dd\omega\,\dd s.
\end{aligned}
\]


Thus, $S_{\kappa,c}$, as given in \eqref{eq:CH-kc}, is decomposed into an exponentially damped wave term on $s=ct$ and an integral over the interior $0\le s<ct$  as
\begin{equation}\label{eq:Skc-decomp}
S_{\kappa,c}(t) g
=\ee^{-\kappa t/2}\mathcal W_c(t)g+J_{\kappa,c}^{(0,0)}(t)g,
\end{equation}
where $\mathcal W_c(t)$ is defined in \eqref{eq:vectorWc-def} and
\begin{equation}\label{eq:J0-def}
J_{\kappa,c}^{(0,0)}(t)g(x)
:=
\int_0^{ct} \int_{\Sphere^2}  K_{0,\kappa,c}(t,s)\,g(x+s\omega)\,s^2\,\dd\omega\,\dd s,
\end{equation}
with the radial kernel
\begin{equation}\label{eq:K0-kc}
K_{0,\kappa,c}(t,s)
:=\frac{\kappa}{8\pi c^2}\ee^{-\kappa t/2} \,
\frac{I_1\!\Big(\frac{\kappa}{2c}\sqrt{c^2t^2-s^2}\Big)}{\sqrt{c^2t^2-s^2}}\quad\mathrm{ for}\quad 0\le s<ct.
\end{equation}
Here the Bessel kernels and their derivatives are evaluated inside the light cone $s<ct$ and then extended by zero for $s\ge ct$.
The derivatives of $S_{\kappa,c}$ could be decomposed as follows.
\begin{lemma}\label{eq:1Dsolutionoperator}
 For all $t>0$ and $g \in C_0^{\infty}(\RR^3)$, the following identities hold.
\begin{equation}\label{eq:dSkc-decomp}
\begin{aligned}
\partial_t S_{\kappa,c}(t)g
&=\ee^{-\kappa t/2}\left[\Big(-\frac{\kappa}{2}+\frac{\kappa^2 t}{8}\Big)\mathcal W_c(t)g
+\partial_t \mathcal W_c(t)g\right]+J_{\kappa,c}^{(1,0)}(t)g,\\
\nabla S_{\kappa,c}(t)g
&=\ee^{-\kappa t/2} \left[\nabla\mathcal W_c(t)g
+\frac{\kappa^2t}{8c}\mathbf W_c(t)g \right] + J_{\kappa,c}^{(0,1)}(t)g,\\
\end{aligned}
\end{equation}
where
\begin{equation}\label{eq:J1-def}
\begin{aligned}
J_{\kappa,c}^{(1,0)}(t)g(x)
&=\int_0^{ct}\int_{\Sphere^2} \partial_t \, K_{0,\kappa,c}(t,s)\,g(x+s\omega)\,s^2\,\dd\omega\,\dd s,\\
J_{\kappa,c}^{(0,1)}(t)g(x)&=-\int_0^{ct}\!\int_{\Sphere^2}
\partial_sK_{0,\kappa,c}(t,s)\,\omega\,g(x+s\omega)s^2\,\dd\omega\,\dd s.
\end{aligned}
\end{equation}
 Moreover, the second-order derivatives satisfy
\begin{equation}\label{eq:hess-S-decomp}
\begin{aligned}
&{}\nabla^2S_{\kappa,c}(t)g
=\ee^{-\kappa t/2}\nabla^2\mathcal W_c(t)g
+\ee^{-\kappa t/2}\frac{\kappa^2t}{8c}\nabla\big(\mathbf W_c(t)g\big) +\ee^{-\kappa t/2}\frac{\kappa^4t^2}{128c^2}
\widetilde{\mathbf W}_c(t)g \\
&\quad+\int_0^{ct}\!\int_{\Sphere^2}
\Bigl[\partial_s^2K_{0,\kappa,c}(t,s)\,\omega\otimes\omega
+\frac{1}{s}\partial_sK_{0,\kappa,c}(t,s)(\mathrm{Id}-\omega\otimes\omega)\Bigr]
g(\cdot+s\omega)s^2\dd\omega\dd s,
\end{aligned}
\end{equation}
and
\nopagebreak[4]
\begin{equation}\label{eq:grad-dt-S-decomp}
\begin{aligned}
\nabla\partial_t S_{\kappa,c}(t)g
&{}=\ee^{-\kappa t/2}\Bigl[
\Bigl(\frac{\kappa^2t}{8}-\frac{\kappa}{2}\Bigr)\nabla\mathcal W_c(t)g
+\nabla\partial_t\mathcal W_c(t)g
+\Bigl(\frac{\kappa^4t^2}{128c}-\frac{\kappa^3t}{16c}\Bigr)\mathbf W_c(t)g\Bigr]\\
&\quad-\int_0^{ct}\!\int_{\Sphere^2}\partial_s\partial_tK_{0,\kappa,c}(t,s)\,\omega\,
g(\cdot+s\omega)s^2\dd\omega\dd s.
\end{aligned}
\end{equation}
Here $\widetilde{\mathbf W}_c$ is defined in Remark~\ref{rem:first-spatial}, and $\mathrm{Id}$ denotes the $3\times3$ identity matrix.
\end{lemma}

\begin{proof} Firstly, the derivative of the wave contribution in \eqref{eq:Skc-decomp} w.r.t. $t$ is
\[
\partial_t\big[\ee^{-\kappa t/2}\mathcal W_c(t)g\big]
=\ee^{-\kappa t/2}\Big(-\frac{\kappa}{2}\mathcal W_c(t)g+\partial_t \mathcal W_c(t)g\Big).
\]
Applying Leibniz's rule, with $K_{0,\kappa,c}(t,ct^-)$ denoting the limit as $s\uparrow ct$, gives
\begingroup
\interdisplaylinepenalty=10000
\begin{align*}
\partial_t J_{\kappa,c}^{(0,0)}(t)g(x)
&=c\int_{\Sphere^2}K_{0,\kappa,c}(t,ct^-)\,g(x+ct\omega)\,(ct)^2\,\dd\omega\\
&\quad+\int_0^{ct}\int_{\Sphere^2}\partial_tK_{0,\kappa,c}(t,s)\,g(x+s\omega)\,s^2\,\dd\omega\,\dd s.
\end{align*}
\endgroup
Since $I_1(z)=z/2+O(z^3)$ as $z\to0$,
\begin{align}\label{interiorasym}
\lim_{s\uparrow ct}\frac{I_1\!\bigl(\frac{\kappa}{2c}\sqrt{c^2t^2-s^2}\bigr)}{\sqrt{c^2t^2-s^2}}
=\frac{\kappa}{4c},\qquad
K_{0,\kappa,c}(t,ct^-)=\frac{1}{4\pi}\ee^{-\frac{\kappa t}{2}}\frac{\kappa^2}{8c^3}.
\end{align}
Thus the first term in $\partial_t J_{\kappa,c}^{(0,0)}(t)g(x)$ is
\[
c\,(ct)^2K_{0,\kappa,c}(t,ct^-)
\int_{\Sphere^2}g(x+ct\omega)\,\dd\omega
=\ee^{-\kappa t/2}\frac{\kappa^2t}{8}\mathcal W_c(t)g(x).
\]
It gives the first identity in \eqref{eq:dSkc-decomp}, with $J_{\kappa,c}^{(1,0)}(t)g(x)$ defined in \eqref{eq:J1-def}.

Secondly, differentiating \eqref{eq:Skc-decomp} in space, we obtain
\begin{equation}\label{eq:grad-S-decomp}
\nabla S_{\kappa,c}(t)g
=\ee^{-\frac{\kappa t}{2}} \nabla\mathcal W_c(t)g+\nabla J_{\kappa,c}^{(0,0)}(t)g.
\end{equation}
By using \(\nabla_x g(x+z)=\nabla_z g(x+z)\) and integrating by parts over \(|z|<ct\), we obtain
\[
\begin{aligned}
\nabla J_{\kappa,c}^{(0,0)}(t)g(x)
&=(ct)^2K_{0,\kappa,c}(t,ct^-)\int_{\Sphere^2}\omega\,g(x+ct\omega)\,\dd\omega \\
& \qquad -\int_0^{ct}\!\int_{\Sphere^2}
\partial_sK_{0,\kappa,c}(t,s)\,\omega\,g(x+s\omega)s^2\dd\omega\dd s.
\end{aligned}
\]
Using \eqref{interiorasym} in the preceding formula and substituting the result into \eqref{eq:grad-S-decomp} gives the second identity in \eqref{eq:dSkc-decomp}, with $J_{\kappa,c}^{(0,1)}(t)g(x)$ defined in \eqref{eq:J1-def}.

Differentiating \eqref{eq:grad-S-decomp} once more in space gives
\begin{equation}\label{eq:grad-S-decompSD}
\begin{aligned}
\nabla^2 S_{\kappa,c}(t)g(x)
&=\ee^{-\frac{\kappa t}{2}}\left[\nabla^2 \mathcal W_c(t)g(x)+\frac{\kappa^2t}{8c}\nabla \bigl(\mathbf W_c(t)g\bigr)(x)\right]\\
&- \int_0^{ct}\!\int_{\Sphere^2}
\partial_s K_{0,\kappa,c}(t,s)\,\omega\otimes\nabla_x g(x+s\omega)s^2\dd\omega\dd s.
\end{aligned}
\end{equation}
Integrating by parts, we can write the integral term in \eqref{eq:grad-S-decompSD} as
\begin{align*}
&-\int_0^{ct}\!\int_{\Sphere^2}
\partial_s K_{0,\kappa,c}(t,s)\,\omega\otimes\nabla_x g(x+s\omega)s^2\dd\omega\dd s \\
=&{ }
-(ct)^2\partial_sK_{0,\kappa,c}(t,ct^-)
\int_{\Sphere^2}\omega\otimes\omega\,g(x+ct\omega)\,\dd\omega\\
&+\int_0^{ct}\!\int_{\Sphere^2}
\Bigl[\partial_s^2K_{0,\kappa,c}(t,s)\,\omega\otimes\omega
+\frac1s\partial_sK_{0,\kappa,c}(t,s)(\mathrm{Id}-\omega\otimes\omega)\Bigr]
g(x+s\omega)s^2\,\dd\omega\,\dd s.
\end{align*}
Using the expansion $I_1(z)/z=\frac12+\frac{z^2}{16}+O(z^4)$ as $z\to0$ in \eqref{eq:K0-kc}, we obtain
\[
\partial_sK_{0,\kappa,c}(t,ct^-)=-\frac{1}{4\pi}\ee^{-\kappa t/2}\frac{\kappa^4t}{128c^4}.
\]
By \eqref{eq:grad-S-decompSD}, this gives  the identity \eqref{eq:hess-S-decomp}. 

Finally, differentiating \(J_{\kappa,c}^{(1,0)}\) in \eqref{eq:J1-def} in space and using the identity obtained from \eqref{eq:K0-kc} by the same expansion,
\begin{equation}\label{eq:edge-traces-K0-K1}
\partial_tK_{0,\kappa,c}(t,ct^-)
=\frac{1}{4\pi}\ee^{-\kappa t/2}
\left(-\frac{\kappa^3}{16c^3}+\frac{\kappa^4t}{128c^3}\right),
\end{equation}
we obtain
\begin{equation}\label{eq:grad-J1-decomp}
\begin{aligned}
\nabla J_{\kappa,c}^{(1,0)}(t)g(x)
&=\ee^{-\kappa t/2}
\left(-\frac{\kappa^3t}{16c}+\frac{\kappa^4t^2}{128c}\right)\mathbf W_c(t)g(x) \\
&\quad-\int_0^{ct}\!\int_{\Sphere^2}
\partial_s\partial_tK_{0,\kappa,c}(t,s)\,\omega\,g(x+s\omega)s^2\,\dd\omega\,\dd s.
\end{aligned}
\end{equation}
 Differentiating the first identity in \eqref{eq:dSkc-decomp} in space and using \eqref{eq:grad-J1-decomp} gives \eqref{eq:grad-dt-S-decomp}. This completes the proof of Lemma \ref{eq:1Dsolutionoperator}.
\end{proof}

We now establish the time decay and asymptotic behavior of the kernel $K_{0,\kappa,c}(t,s)$ and its derivatives. 
To do so, for \(0\le |x|= s<ct\),  we set
\begin{equation}\label{eq:y-def-main}
\alpha:=\frac{s}{ct},\qquad
y(t,s):=\frac{\kappa t}{2}\sqrt{1-\alpha^2}.
\end{equation}
 The radial operator kernel $K_{0,\kappa,c}(t,s)$ can be rewritten as
\begin{equation}\label{eq:K0-I1-over-y-expandedPr}
K_{0,\kappa,c}(t,s)
=
\frac1{4\pi}\ee^{-\frac{\kappa t}{2}}\frac{\kappa^2}{4c^3}\frac{I_1(y)}{y},
\end{equation}
and the heat kernel is denoted as
\begin{align}\label{eq:heatoperator}
p_{\kappa,c}(t,s)=\Big(\frac{\kappa}{4\pi c^2t}\Big)^{3/2}\ee^{-\frac{\kappa s^2}{4c^2t}}.  
\end{align}

The estimates of $K_{0,\kappa,c}$ are stated in the following lemma.

\begin{lemma}\label{prop:full-radial-kernel-estimatesPr}
Fix $\kappa,c>0$, and let $p_{\kappa,c}(t,s)$ denote the radial form of the heat kernel \eqref{eq:heat-kernel} with $s=|x|$.
Let $1\le r<\infty$ and $\ell_i,m_i\in\mathbb N_0$ $(i=1,2)$. For $t>0$ and $m_1\le1$, it holds
\begin{align}
&\left\|\partial_s^{\ell_1}\partial_t^{m_1} K_{0,\kappa,c}(t,\cdot)\right\|_{L^r([0,\infty),s^2\dd s)}
\le C_r(1+t)^{-\frac{3+\ell_1}{2}-m_1+\frac{3}{2r}}, &&\ell_1+m_1\le2,\label{eq:full-radial-zero-main}\\
& \left\|s^{-1}\partial_s K_{0,\kappa,c}(t,\cdot)\right\|_{L^r([0,\infty),s^2\dd s)}
\le C_r(1+t)^{-\frac52+\frac{3}{2r}}.\label{eq:full-radial-negative-main}
\end{align}
Moreover, for $t \gg 1$, the following estimate holds for the difference of the kernels and its derivatives.
\begin{equation}\label{eq:full-radial-zero-mainDifference}
\left\|\partial_s^{\ell_2}\partial_t^{m_2}\bigl[K_{0,\kappa,c}(t,\cdot)-\kappa^{-1}p_{\kappa,c}(t,\cdot)\bigr]\right\|_{L^r([0,\infty),s^2\dd s)}
\le C_rt^{-\frac{5+\ell_2}{2}-m_2+\frac{3}{2r}},\quad \ell_2+m_2\le1.
\end{equation}
\end{lemma}
\begin{proof}
\renewcommand{\qedsymbol}{}
The proof of Lemma \ref{prop:full-radial-kernel-estimatesPr} is technical and tedious. We defer the proof to Appendix~\ref{app:radial-kernel-proof}.
\end{proof}



We next estimate the spherical means and their derivatives.


\begin{lemma}\label{lem:explicit-wave-estimates}
Let \(\ell,\nu\in\mathbb N_0\) satisfy \(\nu\le1\) and \(\ell+\nu\le2\). Then the following assertions hold:

\noindent(1) If \(2\le p<\infty\), the following estimates hold for all \(t>0\)
\begin{equation}\label{eq:spherical-means-Hsp}
\begin{aligned}
\|\nabla^\ell\partial_t^\nu\mathcal W_c(t)g\|_{L^p}
&\le C(1+t)\|g\|_{H^{s_p+\max\{\ell+\nu-1,0\}}},\\
\|\nabla^\ell\mathbf W_c(t)g\|_{L^p}
&\le C(1+t)\|g\|_{H^{s_p}},\qquad \ell=0,1.
\end{aligned}
\end{equation}

\noindent(2) If \(1<p<2\), it holds that for all \( t> 0\)
\begin{equation}\label{eq:spherical-spatial-lowp}
\begin{aligned}
\|\nabla^\ell\partial_t^\nu\mathcal W_c(t)g\|_{L^p}
&\le C(1+t)\|g\|_{W^{\ell+\nu,p}},\\
\|\nabla^\ell\mathbf W_c(t)g\|_{L^p}
&\le C(1+t)\|g\|_{W^{\ell,p}},\qquad \ell=0,1.
\end{aligned}
\end{equation}
\end{lemma}

\begin{proof}
For $2\le p<\infty$, the Sobolev embedding gives
\[
\|h\|_{L^p}\le C \|h\|_{H^{s_p}},
\quad \mathrm{with}\quad s_p=3(\frac12-\frac1p).
\]
The scalar spherical mean has the Fourier representation
\[
\widehat{\mathcal W_c(t)g}(\xi)
=\frac{\sin(ct|\xi|)}{c|\xi|}\widehat g(\xi),
\qquad
\widehat{\partial_t\mathcal W_c(t)g}(\xi)
=\cos(ct|\xi|)\widehat g(\xi).
\]
For all $\xi\ne0$, one has
\[
\begin{aligned}
&\left|\frac{\sin(ct|\xi|)}{c|\xi|}\right|\le1+t, \quad
|\xi|\left|\frac{\sin(ct|\xi|)}{c|\xi|}\right|\le\frac1c,\quad |\xi|^2\left|\frac{\sin(ct|\xi|)}{c|\xi|}\right|\le\frac{|\xi|}{c},\\[2mm]
&  |\cos(ct|\xi|)|\le1,\quad |\xi|\,|\cos(ct|\xi|)|\le|\xi|.
\end{aligned}
\]
By Plancherel's theorem and Sobolev embedding, we obtain
\[
\begin{aligned}
&\|\mathcal W_c(t)g\|_{L^p}\lesssim \|\mathcal W_c(t)g\|_{H^{s_p}}\lesssim (1+t)\|g\|_{H^{s_p}}, \\
&\|\nabla \mathcal W_c(t)g\|_{L^p}
\lesssim \|\nabla \mathcal W_c(t)g\|_{H^{s_p}}
\lesssim  \|g\|_{H^{s_p}},\quad \|\partial_t \mathcal W_c(t)g\|_{L^p}\lesssim  \|g\|_{H^{s_p}},\\
&\|\nabla^2\mathcal W_c(t)g\|_{L^p}
\lesssim  \|\nabla^2\mathcal W_c(t)g\|_{H^{s_p}}
 \lesssim \|\nabla g\|_{H^{s_p}},\quad \|\nabla\partial_t\mathcal W_c(t)g\|_{L^p}
 \lesssim \|\nabla g\|_{H^{s_p}}.
\end{aligned}
\]

For the vector mean, we set $\varphi(z)=\sin z/z$ with $\varphi(0)=1$. The Fourier transform of the vector spherical mean is
\[
\widehat{\mathbf W_c(t)g}(\xi)
=-\ii t\varphi'(ct|\xi|)\frac{\xi}{|\xi|}\widehat g(\xi).
\]
Since the functions $\varphi'=\frac{z\cos z-\sin z}{z^2}$ and $z\varphi'(z)=\cos z-\varphi(z)$ are bounded, we have
\[
t|\varphi'(ct|\xi|)|\lesssim t,
\qquad t|\xi|\,|\varphi'(ct|\xi|)|\lesssim 1.
\]
By Plancherel's theorem and Sobolev embedding, we obtain
\[
\begin{aligned}
\|\mathbf W_c(t)g\|_{L^p}
\lesssim \|\mathbf W_c(t)g\|_{H^{s_p}}
 \lesssim t\|g\|_{H^{s_p}},\quad \|\nabla\mathbf W_c(t)g\|_{L^p}
\lesssim \|\nabla\mathbf W_c(t)g\|_{H^{s_p}}
\lesssim \|g\|_{H^{s_p}}.
\end{aligned}
\]
This proves \eqref{eq:spherical-means-Hsp}.

For $1<p<2$, Minkowski's inequality gives
\[
\begin{aligned}
\|\nabla^\ell\mathcal W_c(t)g\|_{L^p}
\lesssim \frac{t}{4\pi}\int_{\Sphere^2}
\|\nabla^\ell g(\cdot+ct\omega)\|_{L^p}\,\dd\omega
\lesssim t\|\nabla^\ell g\|_{L^p}
\lesssim t\|g\|_{W^{\ell,p}},\quad \ell=0,1,2.
\end{aligned}
\]
Differentiating the scalar mean in time yields
\[
\partial_t\nabla^\ell \mathcal W_c(t)g
=\frac1{4\pi}\int_{\Sphere^2}\nabla^{\ell} g(\cdot+ct\omega)\,\dd\omega
+\frac{ct}{4\pi}\int_{\Sphere^2}(\omega\cdot\nabla)\nabla^\ell g(\cdot+ct\omega)\,\dd\omega, \quad \ell=0,1.
\]
Thus, Minkowski's inequality is applied to this identity to yield the first estimate in \eqref{eq:spherical-spatial-lowp}. Moreover, the vector estimate in \eqref{eq:spherical-spatial-lowp} follows in the same way since $|\omega|=1$. This completes the proof of Lemma \ref{lem:explicit-wave-estimates}.
\end{proof}

This Lemma gives the estimates of the spherical mean in the range of \(1<p<\infty\). 
  In the region \(2\le p<\infty\), the Fourier multiplier bounds and the Sobolev embedding \mbox{\(H^{s_p}(\RR^3)\hookrightarrow L^p(\RR^3)\)} give \eqref{eq:spherical-means-Hsp}. Since \(1+s_p<5/2\), \(H^3\) regularity of the data suffices for \eqref{eq:spherical-means-Hsp}.
For \(1<p<2\), the Sobolev embedding used in \eqref{eq:spherical-means-Hsp} no longer applies, so we obtain \eqref{eq:spherical-spatial-lowp} by applying Minkowski's inequality directly to the spherical integrals. For the wave profiles in \eqref{eq:W0-kc}, this requires \(L^p\) control of at most one spatial derivative of the initial data. Since \(H^3(\RR^3)\) does not embed into \(W^{1,p}(\RR^3)\) in this range, we use the additional \(W^{1,p}\) assumption of Theorem~\ref{thm:optimal-decay} to obtain \eqref{eq:N5-wave-profile-algebraic-bound}.

The estimates of the solution operator $S_{\kappa,c}$ are stated as follows.
\begin{proposition}\label{prop:scalar-estimates-pge2}\label{prop:scalar-estimates-lowp}
Suppose $f$ is smooth. Let \(\ell,\nu\in\mathbb N_0\) satisfy \(\nu\le1\) and \(\ell+\nu\le2\). Then, there exists some constant \(0<\theta<\kappa/2\) such that the following assertions are true.

\noindent(1) For \(2\le p<\infty\) and \(1\le q\le p\), one has for all \(t\ge0\)
\begin{equation}\label{eq:scalar-high-p-unified}
\|\nabla^\ell\partial_t^\nu S_{\kappa,c}(t)f\|_{L^p}
\le C (1+t)^{-\sigma_{p,q}-\ell/2-\nu}\|f\|_{L^q}
+C  e^{-\theta t}\|f\|_{H^{s_p+\max\{\ell+\nu-1,0\}}}.
\end{equation}

\noindent(2) For \(1<p<2\) and all \(t\ge0\), we have
\begin{equation}\label{eq:scalar-low-p-unified}
\|\nabla^\ell\partial_t^\nu S_{\kappa,c}(t)f\|_{L^p}
\le C (1+t)^{-\sigma_p-\ell/2-\nu}\|f\|_{L^1}
+C  e^{-\theta t}\|f\|_{W^{\ell+\nu,p}}.
\end{equation}
\end{proposition}

\begin{proof}
For $2\le p<\infty$ and $1\le q\le p$, we choose $r$ such that $\frac{3}{2r}=\frac32-\sigma_{p,q}$. For $1<p<2$, we take $q=1$ and choose $r$ such that $\frac{3}{2r}=\frac32-\sigma_{p}$ where $\sigma_{p,1}=\sigma_p$. In the integral below, the angular factor $A(\omega)$ is $1$ for $\ell=0$,
$-\omega$ for $\ell=1$, and $\omega\otimes\omega$ for $\ell=2$.
Since these factors are bounded on $\Sphere^2$, Young's inequality
(Lemma~\ref{cor:polar-young}) and \eqref{eq:full-radial-zero-main} give
\[
\begin{aligned}
& \bigg\|\int_0^{ct}\!\int_{\Sphere^2}\partial_s^\ell\partial_t^\nu K_{0,\kappa,c}(t,s)\,
 A(\omega) f(\cdot+s\omega)s^2\,\dd\omega\,\dd s\bigg\|_{L^p}\\
&\lesssim \left(4\pi\int_0^{ct}|\partial_s^\ell\partial_t^\nu K_{0,\kappa,c}(t,s)|^r s^2\,\dd s\right)^{\frac1r}\!\|f\|_{L^q}\lesssim (1+t)^{-\sigma_{p,q}-\ell/2-\nu}\|f\|_{L^q}.
\end{aligned}
\]
Here we take $(\ell,\nu)=(2,0)$ for the radial Hessian term in \eqref{eq:hess-S-decomp}.
Since $|\mathrm{Id}-\omega\otimes\omega|\lesssim1$ on $\Sphere^2$,
Lemma~\ref{cor:polar-young} and the bound for $\frac1s\partial_sK_{0,\kappa,c}$ in \eqref{eq:full-radial-negative-main} give
\[
\begin{aligned}
& \left\|\int_0^{ct}\!\int_{\Sphere^2}
 \frac1s\partial_s K_{0,\kappa,c}\,
 (\mathrm{Id}-\omega\otimes\omega)\,f(\cdot+s\omega)s^2\dd\omega\dd s\right\|_{L^p} \\
&\lesssim \left(4\pi\int_0^{ct}
 \left|\frac1s\partial_s K_{0,\kappa,c}\right|^r s^2\dd s\right)^{\frac1r}\|f\|_{L^q}\\
&\lesssim (1+t)^{-\frac52+\frac{3}{2r}}\|f\|_{L^q}
 =(1+t)^{-1-\sigma_{p,q}}\|f\|_{L^q}.
\end{aligned}
\]
For the tensor spherical term in \eqref{eq:hess-S-decomp}, Minkowski's inequality gives
\[
\left\|\frac{t}{4\pi}\int_{\Sphere^2}
\omega\otimes\omega\,f(\cdot+ct\omega)\,\dd\omega\right\|_{L^p}
\lesssim t\|f\|_{L^p},\qquad 1<p<\infty.
\]

Lemma~\ref{lem:explicit-wave-estimates} and the bound \((1+t)^3\ee^{-\kappa t/2}\lesssim_{\theta}\ee^{-\theta t}\) for \(0<\theta<\kappa/2\) give the exponential terms in \eqref{eq:scalar-high-p-unified} and \eqref{eq:scalar-low-p-unified}. This completes the proof.
\end{proof}

\section{Global existence and preliminary time decay}\label{sec:N4}

The global existence of solutions to \eqref{eq:perturbed-euler} for small initial data follows by a continuity argument combining local existence with a priori energy estimates. With the global solution in hand, we prove the preliminary time-decay estimates in Theorem~\ref{thm:global-decay} using bounds for $S_{\kappa,c}$ and its derivatives to control the lower-order derivatives of the solution and energy estimates to control its higher-order derivatives.

\subsection{Global existence of solutions to the damped Euler system}\label{sec:N2}
To derive the energy estimate for global existence, we write \eqref{eq:perturbed-euler} in terms of \(u=m/(\bar\rho+\rho)\) as
\begin{equation}\label{eq:N2-system}
\begin{cases}
\rho_t+\nabla\!\cdot((\bar\rho+\rho)u)=0,\\
u_t+\kappa u+a(\rho)\nabla\rho=-u\cdot\nabla u,
\end{cases}
\end{equation}
where \(a(\rho):=p'(\bar\rho+\rho)/(\bar\rho+\rho)\). The local existence theory for symmetrizable hyperbolic systems gives the following result.
\begin{proposition}\label{prop:N2-local-existence}
Let \(N\ge3\). Suppose that \((\rho_0,u_0) \in H^N\times (H^N)^3\) satisfies \(\bar\rho+\rho_0\ge\bar\rho/2\). 
Then, there exists a constant $T_0>0$ such that \eqref{eq:N2-system} admits a unique solution
\[
\begin{aligned}
(\rho,u)\in{} C \bigl([0,T_0);H^N \bigr)  \times \left(C\bigl([0,T_0);H^N \bigr) \right)^3
\end{aligned}
\]
which satisfies \(\bar\rho+\rho(t,x)\ge\bar\rho/4\) for \(0\le t<T_0\) and \(x\in\RR^3\).
\end{proposition}

To derive the global existence of the perturbation, for $N\ge 3$ and a sufficiently small \(\eta>0\), we introduce the energy functional and the corresponding dissipation as
\begin{equation}\label{eq:N2-EN}
\begin{aligned}
E_N(t):={}&\frac12\sum_{|\alpha|\le N}\int_{\RR^3}
\bigl[a(\rho(t))|\partial^\alpha\rho(t)|^2+(\bar\rho+\rho(t))|\partial^\alpha u(t)|^2\bigr]\,\dd x\\
&+\eta\sum_{|\alpha|\le N-1}\la\nabla\partial^\alpha\rho(t),\partial^\alpha u(t)\ra,
\\
D_N(t):=& \|u(t)\|_{H^N}^2+\|\nabla\rho(t)\|_{H^{N-1}}^2.
\end{aligned}
\end{equation}

 Then, the existence of the classical solution to system \eqref{eq:N2-system} is stated as follows.

\begin{proposition}\label{prop:N2-global-existence}
Let \(N\ge3\). Assume \(\|(\rho_0,u_0)\|_{H^N}\) is sufficiently small. Then, for all $T>0$, the system \eqref{eq:N2-system} admits a solution $(\rho,u) \in C([0,T],H^N(\mathbb{R}^3)) \times (C([0,T],H^N(\mathbb{R}^3)))^3$ such that  
\begin{equation}\label{eq:N2-global-bound}
E_N(t)+\frac{\lambda}{2}\int_0^tD_N(s)\dd s\le E_N(0),\qquad 0\le t\le T.
\end{equation}
Furthermore, there is $C_{\lambda}>0$ such that the pair of functions $(\rho,m) $ with $m=(\bar{\rho}+ \rho) u$ satisfies
\begin{equation}\label{eq:N2-global-boundMou}
\|(\rho,m)\|_{H^N}^2 + C_{\lambda}\int_0^t  \left(\|m(s)\|_{H^N}^2+\|\nabla\rho(s)\|_{H^{N-1}}^2\right)\dd s\lesssim \|(\rho_0,u_0)\|_{H^N}^2,\quad 0\le t\le T.
\end{equation}
\end{proposition}
\begin{proof}
Let \((\rho,u)\) be the local solution given by Proposition~\ref{prop:N2-local-existence}, and let \([0,T]\) be any interval on which it exists. The classical energy estimate gives
\begin{equation}\label{eq:N2-energy-ineq}
\frac{\dd}{\dd t}E_N(t)+\lambda D_N(t)
\le C\|(\rho,u)(t)\|_{W^{1,\infty}}D_N(t),\qquad 0\le t\le T,
\end{equation}
where \(\lambda,C>0\) are independent of \(T\). Assume for now that
\begin{align}\label{HYFGS} \sup_{0\le t\le T}\|(\rho,u)(t)\|_{W^{1,\infty}}\le\delta_0\quad {\rm where}\quad 0<\delta_0 \ll 1.\end{align}
By taking \(C\delta_0\le\lambda/2\), from \eqref{eq:N2-energy-ineq}, we obtain
\begin{align}\label{AprioriHypothesis}\frac{\dd}{\dd t}E_N(t)+\frac{\lambda}{2} D_N(t) \leq 0. \end{align}
Integrating \eqref{AprioriHypothesis} over \([0,t]\) gives \eqref{eq:N2-global-bound}.

Moreover, the density satisfies \(\bar\rho+\rho\ge\bar\rho/2\) for sufficiently small $\delta_0$ from the assumption \eqref{HYFGS}. Since \(a(0)=p'(\bar\rho)/\bar\rho>0\), there exists a constant $C>1$ such that
\begin{equation}\label{positivelyofdensity}
0<C^{-1}\le a(\rho(t,x))\le C,
\qquad (t,x)\in[0,T]\times\mathbb R^3.
\end{equation}
So, for \(\eta\) fixed sufficiently small, it holds
\[
E_N(t)\sim \|\rho(t)\|_{H^N}^2+\|u(t)\|_{H^N}^2.
\]
Combining this equivalence with \eqref{eq:N2-global-bound}, we obtain \[\|(\rho, u)(t)\|_{H^N} \leq C\|(\rho_0, u_0)\|_{H^N} \quad \mathrm{for ~ all}\quad 0\leq t \leq T.\]
For sufficiently small initial data, Sobolev embedding improves the bound in \eqref{HYFGS} to \(\delta_0/2\). Global existence then follows by continuation using Proposition~\ref{prop:N2-local-existence}.

Applying the product and composition estimates in \cite{BahouriCheminDanchin2011} to \(m=(\bar\rho+\rho)u\) and \(u=m/(\bar\rho+\rho)\), we obtain \(\|m(t)\|_{H^N}\sim\|u(t)\|_{H^N}\) uniformly for \(0\le t\le T\). Estimate \eqref{eq:N2-global-boundMou} then follows from \eqref{eq:N2-global-bound}.
 This completes the proof of Proposition \ref{prop:N2-global-existence}.
\end{proof}

\subsection{Time-decay estimates}\label{subsec:N4-bootstrap}\label{subsec:N4-decay}

We work with \((\rho,m)\) instead of $(\rho,u)$ because the nonlinear source in \eqref{eq:perturbed-euler} has the form \((0,\mathcal N)\) where \(\mathcal N\) has a divergence form. This structure allows us to move the spatial derivatives onto \(S_{\kappa,c}\) in the Duhamel formulas and thereby gain suitable time decay in the estimates. Assuming in addition that \(\rho_0\in L^1\), \(m_0\in(L^1)^3\), and \(M_0\) is sufficiently small, we use bounds for \(S_{\kappa,c}\) and its derivatives to estimate the lower-order derivatives of the linear and nonlinear terms in \eqref{Thesolutionexpression}. Combining these bounds with the energy inequality for the higher-order derivatives gives the decay estimates in Theorem~\ref{thm:global-decay}.

The representation \eqref{eq:intro-rho-repr-Skc}, together with the perturbation system~\eqref{eq:perturbed-euler}, gives the Duhamel formulas for the solution $(\rho,m)$:
\begin{align}
\rho(t,x)&=S_{\kappa,c}(t)(\kappa\rho_0-\nabla\!\cdot m_0)+\partial_tS_{\kappa,c}(t)\rho_0  -\int_0^tS_{\kappa,c}(t-s)\nabla\!\cdot\mathcal N(\rho,m)(s)\,\dd s \notag\\
 & =: \rho^{\mathrm L}+\rho^{\mathrm{NL}},\label{eq:N3-rho}\\
m(t,x)&=\ee^{-\kappa t}\PP m_0-c^2\nabla S_{\kappa,c}(t)\rho_0+\partial_tS_{\kappa,c}(t)\QQ m_0\notag\\
&\quad+\int_0^t\Big[\ee^{-\kappa(t-s)}\PP\mathcal N(\rho,m)(s)
+\partial_tS_{\kappa,c}(t-s)\QQ\mathcal N(\rho,m)(s)\Big]\,\dd s\notag\\
&=: m^{\mathrm L}+m^{\mathrm{NL}}.\label{eq:N3-m}
\end{align}

To derive the time decay of the solution of \eqref{eq:perturbed-euler}, for any $T>0$, we set
\begin{equation}\label{eq:N4-bootstrap-1}
\mathcal M(T):=\sup_{0\le t\le T}
\left[(1+t)^{\frac 34}\|\rho(t)\|_{L^2}
+(1+t)^{\frac54}\bigl(\|m(t)\|_{H^3}+\|\nabla\rho(t)\|_{H^2}\bigr)\right].
\end{equation}
We first give the estimate of the linear part $\rho^{\mathrm L}$ and $m^{\mathrm L}$.
\medskip
\begin{proposition}\label{Linearestimates} Let $M_0=\|(\rho_0,m_0)\|_{H^N\cap L^1}<\infty$ for $N\geq 3$. Then, the linear part $(\rho^{\mathrm L},m^{\mathrm L})$ in
\eqref{eq:N3-rho}--\eqref{eq:N3-m} satisfies
\begin{equation}\label{N3:EStimateDecayR}
\sup_{t\geq 0}\left[(1+t)^{\frac{3}{4}} \|\rho^{\mathrm L}(t)\|_{L^2}+ (1+t)^{5/4}\left(\|m^{\mathrm L}(t)\|_{H^1}+\|\nabla\rho^{\mathrm L}(t)\|_{L^2}\right)\right]
 \leq CM_0.
\end{equation}
\end{proposition}
\begin{proof} Applying Proposition~\ref{prop:scalar-estimates-pge2} with \((p,q)=(2,1)\) to the linear part $\rho^{\mathrm L}$ of the density, for $k=0,1$, we obtain
\[
\begin{aligned}
\| \nabla^k \rho^{\mathrm L}(t)\|_{L^2}
&\lesssim\|\nabla^k S_{\kappa,c}(t)\rho_0\|_{L^2}
+\|\nabla \nabla^k S_{\kappa,c}(t)m_0\|_{L^2}
+\|\partial_t\nabla^k S_{\kappa,c}(t)\rho_0\|_{L^2}\\
&\lesssim\bigl[(1+t)^{-\frac{3}{4}-\frac{k}{2}}+(1+t)^{-\frac{7}{4}-\frac{k}{2}}\bigr]\|\rho_0\|_{L^1}
+(1+t)^{-\frac{5}{4}-\frac{k}{2}}\|m_0\|_{L^1}\\
& \qquad +\ee^{-\theta t}\|(\rho_0,m_0)\|_{H^1}\\
&\lesssim(1+t)^{-\frac34-\frac{k}{2}}M_0.
\end{aligned}
\]
For momentum, we apply the scalar \(L^1\to L^2\) estimates first, and then use the \(L^2\)-boundedness of \(\PP\) and \(\QQ\). Since the Helmholtz projections commute with the scalar operators and spatial derivatives, for \(k=0,1\), one has
\[
\begin{aligned}
\|\nabla^k m^{\mathrm L}(t)\|_{L^2}
&\lesssim\ee^{-\kappa t}\|\nabla^km_0\|_{L^2}
+\|\nabla^{k+1}S_{\kappa,c}(t)\rho_0\|_{L^2}
+\|\nabla^k\partial_tS_{\kappa,c}(t)m_0\|_{L^2}\\
&\lesssim(1+t)^{-\frac54-\frac{k}{2}}\|\rho_0\|_{L^1}
+(1+t)^{-\frac74-\frac{k}{2}}\|m_0\|_{L^1}
+\ee^{-\theta t}\|(\rho_0,m_0)\|_{H^k}\\
&\lesssim(1+t)^{-\frac{5}{4}-\frac{k}{2}}M_0.
\end{aligned}
\]
This proves \eqref{N3:EStimateDecayR}, which completes the proof of Proposition \ref{Linearestimates}.
 \end{proof}
\medskip
Secondly, we give the estimates of $\nabla^k(\rho^{\rm NL},m^{\rm NL})$ for $k=0,1$ in the $L^2$ norm.  Let $(\rho,m) \in C([0,T], H^N(\mathbb{R}^3)) \times (C([0,T],H^N(\mathbb{R}^3)))^3 $ for $N\ge 3$ be the solution of \eqref{eq:perturbed-euler}. The nonlinear source is rewritten as
\begin{equation}\label{eq:N4-divN-new}
\begin{aligned}
\mathcal N(\rho,m) =-\nabla\!\cdot\mathcal F-\nabla\mathcal G, 
\end{aligned}
\end{equation}
where
\begin{equation}\label{eq:N4-source-structure-new}
\mathcal F=\left(\frac{m_i m_j}{\bar\rho+\rho}\right)_{ij},\qquad
\mathcal G(\rho)=p(\bar\rho+\rho)-p(\bar\rho)-c^2\rho.
\end{equation}
Then, the estimates of \(\mathcal F\) and \(\mathcal G\) are given in the following lemma.
\begin{lemma}\label{lem:N4-low-source-M1}
 Let $0<T<\infty$, and let $\mathcal M(T)<\infty$ be defined in \eqref{eq:N4-bootstrap-1}. Then, for $0\le t\le T$,  it holds
\begin{align}
\|\nabla^{k}\mathcal F(t)\|_{L^1}
&\lesssim (1+t)^{-\frac52}\mathcal M^2(T),\quad k=0,1,\label{eq:N4-M1-FG-L1}\\[2mm]
\|\nabla^{k} \mathcal G(t)\|_{L^1}
&\lesssim (1+t)^{-\frac32-\frac{k}{2}}\mathcal M^2(T),\quad k=0,1,\label{eq:N4-M1-gradFG-L1}
\end{align}
and
\begin{align}
\|\nabla^k \nabla (\mathcal F, \mathcal G)(t)\|_{L^2}
&\lesssim (1+t)^{-\frac 52}
\mathcal M^2(T),\quad k=0,1.\label{eq:N4-M1-N-L2}
\end{align}
\end{lemma}

\begin{proof}
\noindent
Since \(N\ge3\) and \(u_0=m_0/(\bar\rho+\rho_0)\), \eqref{eq:N2-global-boundMou} and Sobolev embedding give
\[
\|\nabla\rho(t)\|_{L^2}+\|\nabla\rho(t)\|_{L^4}+\|\nabla^2\rho(t)\|_{L^2}
\lesssim \|\rho(t)\|_{H^3}\lesssim M_0\lesssim 1.
\]
The density lower bound, H\"older's inequality, and \eqref{eq:N4-bootstrap-1} yield
\begin{align*}
\|\mathcal F(t)\|_{L^1}
&\lesssim \|m(t)\|_{L^2}^2\lesssim (1+t)^{-5/2}\mathcal M^2(T),\\
\|\nabla\mathcal F(t)\|_{L^1}
&\lesssim \|m(t)\|_{L^2}\|\nabla m(t)\|_{L^2}
 +\|m(t)\|_{L^4}^2\|\nabla\rho(t)\|_{L^2}\\
&\lesssim \|m(t)\|_{H^3}^2\lesssim (1+t)^{-5/2}\mathcal M^2(T).
\end{align*}

Since $\mathcal G(0)=\mathcal G'(0)=0$, Taylor's formula gives
\(|\mathcal G(\rho)|\lesssim |\rho|^2\), and the chain rule gives
\(|\nabla\mathcal G(\rho)|\lesssim |\rho|\,|\nabla\rho|\).
Hence, for $k=0,1$, one has
\[
\|\nabla^k \mathcal G(t)\|_{L^1}
\lesssim \|\rho(t)\|_{L^2}\|\nabla^k \rho(t)\|_{L^2}
\lesssim (1+t)^{-\frac32-\frac{k}{2}}\mathcal M^2(T).
\]
These estimates yield \eqref{eq:N4-M1-FG-L1} and \eqref{eq:N4-M1-gradFG-L1}.

By the Gagliardo-Nirenberg-Sobolev embedding inequality in three dimensions,
 we get that
\[\begin{aligned}
\|(\rho,m)(t)\|_{L^\infty}
&\lesssim \|\nabla (\rho,m)(t)\|_{L^2}^{\frac12}\|\nabla^2 (\rho,m)(t)\|_{L^2}^{\frac12} \lesssim(1+t)^{-\frac 54}\,\mathcal M(T),
\\[2mm]
\|\nabla(\rho,m)(t)\|_{L^4}
&\lesssim \|\nabla (\rho,m)(t)\|_{L^2}^{\frac 14}\|\nabla^2 (\rho,m)(t)\|_{L^2}^{\frac 34} \lesssim (1+t)^{-\frac 54}\,\mathcal M(T).
\end{aligned}
\]
Since
\(
|\nabla\mathcal G(t)| \lesssim |\rho(t)|\,| \nabla \rho(t)|,\,
|\nabla^2\mathcal G(t)|\lesssim |\rho(t)|\,|\nabla^2\rho(t)|+|\nabla\rho(t)|^2,
\) 
we obtain
\[
\|\nabla^{k}\nabla \mathcal G(t)\|_{L^2}
\lesssim \|\rho\|_{L^\infty}\|\nabla\rho(t)\|_{H^1}+\|\nabla\rho(t)\|_{L^4}^2
\lesssim (1+t)^{-\frac52}\mathcal M^2(T),\quad k=0,1.
\]
Moreover, the nonlinear term $\mathcal F$ is estimated by
 \begin{align*} 
  |\nabla\mathcal F(t)| \lesssim &|m(t)|\, |\nabla m(t)|+ |\nabla \rho(t)|\, |m(t)|^2\notag\\[2mm]
|\nabla^2\mathcal F(t)| \lesssim & |m(t)|\,|\nabla^2m(t)|+|\nabla m(t)|^2
+|\nabla\rho(t)|\,|m(t)|\,|\nabla m(t)|\\[2mm]
&+|\nabla^2\rho(t)|\,|m(t)|^2
+|\nabla\rho(t)|^2|m(t)|^2. \notag
\end{align*}
Thus, for all $0\leq t\leq T$, one has
\begin{align*}
\|\nabla\mathcal F(t)\|_{L^2}
&\lesssim \|m(t)\|_{L^\infty}\|\nabla m(t)\|_{L^2}
 +\|\nabla\rho(t)\|_{L^2}\|m(t)\|_{L^\infty}^2\\[2mm]
&\lesssim \bigl(1+\|\nabla\rho(t)\|_{L^2}\bigr)\|m(t)\|_{H^3}^2
 \lesssim (1+t)^{-5/2}\mathcal M^2(T),\\[2mm]
\|\nabla^2\mathcal F(t)\|_{L^2}
&\lesssim \|m(t)\|_{L^\infty}\|\nabla^2m(t)\|_{L^2}+\|\nabla m(t)\|_{L^4}^2
 +\|\nabla\rho(t)\|_{L^4}\|m(t)\|_{L^\infty}\|\nabla m(t)\|_{L^4}\\[2mm]
&\quad +\|\nabla^2\rho(t)\|_{L^2}\|m(t)\|_{L^\infty}^2
 +\|\nabla\rho(t)\|_{L^4}^2\|m(t)\|_{L^\infty}^2\\[2mm]
&\lesssim \bigl(1+\|\nabla\rho(t)\|_{L^4}+\|\nabla^2\rho(t)\|_{L^2}
 +\|\nabla\rho(t)\|_{L^4}^2\bigr)\|m(t)\|_{H^3}^2\\[2mm]
&\lesssim (1+t)^{-5/2}\mathcal M^2(T).
\end{align*}
These estimates yield the estimate \eqref{eq:N4-M1-N-L2} for $k=0,1 $. This completes the proof of Lemma \ref{lem:N4-low-source-M1}.
\end{proof}

We now use \eqref{eq:N4-M1-FG-L1}--\eqref{eq:N4-M1-N-L2} to achieve the estimate of the nonlinear parts \(\rho^{\mathrm{NL}}\) and \(m^{\mathrm{NL}}\).

\begin{proposition}\label{prop:N4-M1-density-duhamel} Let $0<T<\infty$. Let $(\rho,m) \in C([0,T], H^N(\mathbb{R}^3)) \times (C([0,T],H^N(\mathbb{R}^3)))^3 $ for $N\ge 3$ be the solution of \eqref{eq:perturbed-euler}, and $\mathcal M(T)$ be defined in \eqref{eq:N4-bootstrap-1}. Then, for $0\le t\le T$, the nonlinear parts $\rho^{\mathrm{NL}}, ~m^{\mathrm{NL}}$ in \eqref{eq:N3-rho}--\eqref{eq:N3-m} satisfy
\begin{align}
\|\nabla^k (\rho^{\mathrm{NL}},m^{\mathrm{NL}})(t)\|_{L^2} \lesssim (1+t)^{-5/4}
\mathcal M^2(T),\quad k=0,1.\label{eq:N4-M1-rho-nl-0-detailed}
\end{align}
\end{proposition}

\begin{proof}
Using \eqref{eq:N4-divN-new} and commuting one spatial derivative with the scalar operator in \eqref{eq:N3-rho} gives
\[
 \nabla^k \rho^{\mathrm{NL}}(t)=\int_0^t \nabla^{1+k} S_{\kappa,c}(t-s)\cdot
\bigl(\nabla\!\cdot\mathcal F(s)+\nabla\mathcal G(s)\bigr)\,\dd s,\quad k=0,1.
\]
By Proposition~\ref{prop:scalar-estimates-pge2} with \(p=2\) and \(q=1\), Lemma~\ref{lem:N4-low-source-M1} and the estimate in Lemma~\ref{lem:time-convolution}, one has
\begin{align*}
\|\nabla^k \rho^{\mathrm{NL}}(t)\|_{L^2}
&\lesssim\int_0^t\Big[(1+t-s)^{-\frac54-\frac k2}
\|\nabla(\mathcal F, \mathcal G)(s)\|_{L^1} +\ee^{-\theta(t-s)}\|\nabla(\mathcal F, \mathcal G)(s)\|_{H^1}\Big]\,\dd s\\
&\lesssim(1+t)^{-\frac54}\mathcal M^2(T), \qquad\qquad k=0,1.
\end{align*}

Since \(\PP\nabla\mathcal G=0\),   \(m^{\mathrm{NL}}\) could be rewritten as
\[
\begin{aligned}
m^{\mathrm{NL}}=& -\int_0^t \Big[ \ee^{-\kappa(t-s)}\PP\nabla\!\cdot\mathcal F(s)+ \partial_tS_{\kappa,c}(t-s)
\QQ \bigl(\nabla\!\cdot\mathcal F+\nabla\mathcal G\bigr)(s)\Big]\,\dd s.
\end{aligned}
\]
 By the \(L^2\)-boundedness of \(\PP\), the estimates of \eqref{eq:N4-M1-N-L2} and Lemma~\ref{lem:time-convolution}, we obtain
\[
\begin{aligned}
 \Big\| \int_0^t \ee^{-\kappa(t-s)}\PP\nabla\!\cdot\mathcal F(s) \dd s \Big\|_{H^1} \leq  \int_0^t\ee^{-\kappa(t-s)}\|\nabla\mathcal F(s)\|_{H^1}\,\dd s
\lesssim   (1+t)^{-\frac54}\mathcal M^2(T).
\end{aligned}
\]
Applying the estimates in Proposition~\ref{prop:scalar-estimates-pge2} with \(p=2\) and \(q=1\) and then using the \(L^2\)-bounded projection \(\QQ\), together with the estimates in Lemmas~\ref{lem:N4-low-source-M1} and~\ref{lem:time-convolution}, we obtain
\begin{align*}
&\| \nabla^{k}\int_0^t \Big[ \partial_tS_{\kappa,c}(t-s)
\QQ \bigl(\nabla\!\cdot\mathcal F+\nabla\mathcal G\bigr)(s)\Big]\,\dd s\|_{L^2}\\
&\lesssim\int_0^t\Big[(1+t-s)^{-\frac74-\frac{k}{2}}\|\nabla(\mathcal F,\mathcal G)(s)\|_{L^1}+\ee^{-\theta(t-s)}\|\nabla(\mathcal F,\mathcal G)(s)\|_{H^1}\Big]\,\dd s\\
&\lesssim(1+t)^{-\frac54}\mathcal M^2(T),\qquad k=0,1.
\end{align*}
These prove \eqref{eq:N4-M1-rho-nl-0-detailed}. This completes the proof of Proposition \ref{prop:N4-M1-density-duhamel}.
\end{proof}

To estimate the higher derivatives, we apply \eqref{eq:N2-energy-ineq} with \(N=3\), and set
\[
E_3^{\mathrm{hi}}(t):=E_3(t)-\frac12\int_{\RR^3}a(\rho(t))\rho(t)^2\,\dd x.
\]
\begin{proposition}\label{proposition:EnergyestimatesifHO} Let $T> 0$. Let \((\rho,u) \in C([0,T],H^N(\mathbb{R}^3)) \times (C([0,T],H^N(\mathbb{R}^3)))^3\) be the solution of \eqref{eq:N2-system} obtained in Proposition \ref{prop:N2-global-existence}. Then, for $0\le t\le T$, it holds \begin{equation}\label{eq:N4-Ehi-conditional}
\begin{aligned}
E_3^{\mathrm{hi}}(t) &\lesssim e^{-\frac \lambda 4 t}E_3^{\mathrm{hi}}(0)
 + \int_0^t e^{-\frac \lambda 4 (t-s)}\|\nabla\rho(s)\|_{L^2}^2\,\dd s.
\end{aligned}
\end{equation}
\end{proposition}
\begin{proof} From  the positivity  \eqref{positivelyofdensity}, one has
\[
E_3^{\mathrm{hi}}(t)\sim D_3(t)=\|u(t)\|_{H^3}^2+\|\nabla\rho(t)\|_{H^2}^2.
\]
From \eqref{eq:N2-energy-ineq}, we obtain
\begin{equation}\label{eq:N2-energy-ineq2}
\frac{\dd}{\dd t}E_3^{\mathrm{hi}}(t)+\lambda D_3(t)
\le -\frac{\dd}{\dd t}\left(\frac12\int_{\RR^3}a(\rho)\rho^2\,\dd x\right)+   C\|(\rho,u)(t)\|_{W^{1,\infty}}D_3(t).
\end{equation}
The continuity equation yields
\[
\begin{aligned}
\frac{\dd}{\dd t}\left(\frac12\int_{\RR^3}a(\rho)\rho^2\,\dd x\right)
=\int_{\RR^3}(\bar\rho+\rho)
\left(a(\rho)+2\rho a'(\rho)+\frac12\rho^2a''(\rho)\right)u\cdot\nabla\rho\,\dd x.
\end{aligned}
\]
Since \(a,a',a''\) are bounded near \(\rho=0\), Young's inequality gives
\[
\begin{aligned}
\left|\int_{\RR^3}(\bar\rho+\rho)
\left(a(\rho)+2\rho a'(\rho)+\frac12\rho^2a''(\rho)\right)u\cdot\nabla\rho\,\dd x \right| \leq C_{\lambda}\| \nabla \rho\|_{L^2}^2 +\frac{\lambda}{4} \|u\|_{L^2}^2.
\end{aligned}
\]
By \eqref{AprioriHypothesis} and \(E_3^{\mathrm{hi}}\sim D_3\), choosing smaller \(\lambda\) if necessary, we obtain
\[
\frac{\dd}{\dd t}E_3^{\mathrm{hi}} (t)+\frac{\lambda}{4} E_3^{\mathrm{hi}}(t)
\le C\|\nabla\rho(t)\|_{L^2}^2.
\]
Multiplying by \(e^{\lambda t/4}\) and integrating over \([0,t]\) gives \eqref{eq:N4-Ehi-conditional}. It completes the proof of Proposition \ref{proposition:EnergyestimatesifHO}.
\end{proof}

\begin{proof}[Proof of Theorem~\ref{thm:global-decay}]
Proposition~\ref{prop:N2-global-existence} gives the global existence of the solution to \eqref{eq:N2-system}.
Combining the homogeneous estimates with Propositions~\ref{Linearestimates} and~\ref{prop:N4-M1-density-duhamel}, we obtain, for \(0\le t\le T\),
\begin{equation}\label{eq:N4-low-order-conditional}
\begin{aligned}
(1+t)^{3/4}\|\rho(t)\|_{L^2}
 +(1+t)^{5/4}\bigl(\|\nabla\rho(t)\|_{L^2}+\|m(t)\|_{H^1}\bigr)\lesssim M_0+\mathcal M^2(T).
\end{aligned}
\end{equation}
From \eqref{eq:N4-Ehi-conditional} and \eqref{eq:N4-low-order-conditional}, using the equivalence of the \(H^3\) norms of \(u\) and \(m\) and the convolution estimate \eqref{eq:time-convolution-exponential}, we obtain
\begin{align*}
\|m(t)\|_{H^3}^2+\|\nabla\rho(t)\|_{H^2}^2
&\lesssim \ee^{-\lambda t/4}E_3^{\mathrm{hi}}(0)
 +\int_0^t\ee^{-\lambda(t-s)/4}\|\nabla\rho(s)\|_{L^2}^2\,\dd s\\
&\lesssim \ee^{-\lambda t/4}M_0^2+\bigl(M_0+\mathcal M^2(T)\bigr)^2
 \int_0^t\ee^{-\lambda(t-s)/4}(1+s)^{-5/2}\,\dd s\\
&\lesssim (1+t)^{-5/2}\bigl(M_0+\mathcal M^2(T)\bigr)^2.
\end{align*}
Thus, taking square roots gives the following estimate
\begin{equation}\label{eq:N4-high-order-conditional}
(1+t)^{5/4}\bigl(\|m(t)\|_{H^3}+\|\nabla\rho(t)\|_{H^2}\bigr)
\lesssim M_0+\mathcal M^2(T).
\end{equation}
From the definition of \(\mathcal M(T)\) in \eqref{eq:N4-bootstrap-1} and the estimates \eqref{eq:N4-low-order-conditional} and \eqref{eq:N4-high-order-conditional}, we obtain
\begin{equation}\label{eq:N4-unified-closure}
\mathcal M(T)\lesssim M_0+\mathcal M^2(T).
\end{equation}
By a continuity argument applied to \eqref{eq:N4-unified-closure}, using \(\mathcal M(0)\lesssim M_0\), we obtain, for sufficiently small \(M_0\),
\begin{equation}\label{eq:N4-M1-closed}
\mathcal M(T)\lesssim M_0,\quad {\rm for~all}~ T>0.
\end{equation}
This gives the decay rate of \eqref{DecayrateofPre}, and the proof of Theorem \ref{thm:global-decay} is completed.
\end{proof}


\section{Singular analysis of the problem}\label{sec:nonlinear-Lp}\label{subsec:N5-asymptotics}
{ In this section, we decompose the linear solution \((\rho^{\mathrm L},m^{\mathrm L})\) into a parabolic part, an exponentially damped part, and a remainder. Then, we prove that the linear remainders decay at a faster rate than the parabolic terms using the estimates in Lemma~\ref{prop:interior-remainder-operator-estimates}. Next, we establish the time decay of the nonlinear terms in \eqref{eq:N3-rho}--\eqref{eq:N3-m} from the time decay of the solution in Theorem \ref{thm:global-decay}. These estimates lead to the singular analysis in Theorem~\ref{thm:nonlinear-profile-remainder}. }

\subsection{Decomposition of the linear solution}\label{sec:main-linear}

Substituting \eqref{eq:Skc-decomp}-\eqref{eq:dSkc-decomp} into \eqref{eq:rho-repr-Skc}--\eqref{eq:m-repr} and using the wave profiles in \eqref{eq:W0-kc}, we decompose the linear part $(\rho^{\rm L},m^{\rm L})$ as follows
\begin{align}\label{eq:rho-decomp}
&\rho^{\mathrm L}(t)=\ee^{-\kappa t/2}W_{\rho,\kappa,c}(t;\rho_0,m_0)
+J_{\kappa,c}^{(0,0)}(t)(\kappa\rho_0-\nabla\!\cdot m_0)+J_{\kappa,c}^{(1,0)}(t)\rho_0,
\\
\label{eq:m-wave-decomp}
&m^{\mathrm L}(t)=\ee^{-\kappa t}\PP m_0
+\ee^{-\kappa t/2} \mathcal W^{\sharp}_{m,\kappa,c}(t;\rho_0,m_0) - c^2 J_{\kappa,c}^{(0,1)}(t)\rho_0
+J_{\kappa,c}^{(1,0)}(t)\QQ m_0.
\end{align}
For each of the interior operators \(J_{\kappa,c}^{(0,0)}(t)\), \(J_{\kappa,c}^{(1,0)}(t)\), and \(J_{\kappa,c}^{(0,1)}(t)\), Lemmas~\ref{eq:1Dsolutionoperator} and~\ref{prop:full-radial-kernel-estimatesPr} give the following \(L^q\to L^p\) estimate for its difference from the corresponding heat operator.
\begin{lemma}\label{prop:interior-remainder-operator-estimates}
Let \(1\le q\le p<\infty\), and let \(\nu,\ell\in\mathbb N_0\) satisfy \(\nu+\ell\le1\). Then, for \(t\gg1\), the following estimate is valid
\begin{equation}\label{eq:interior-heat-difference}
 \left\|\bigl(J_{\kappa,c}^{(\nu,\ell)}(t)
       -\kappa^{-1}\nabla^\ell\partial_t^\nu P_{\kappa,c}(t)\bigr)g\right\|_{L^p}
 \lesssim t^{-\sigma_{p,q}-1-\ell/2-\nu}\|g\|_{L^q}.
\end{equation}
\end{lemma}
\begin{proof}
For \(\nu=0,1\), \eqref{eq:J0-def} and \eqref{eq:J1-def} give
\[
\bigl(J_{\kappa,c}^{(\nu,0)}(t)-\kappa^{-1}\partial_t^\nu P_{\kappa,c}(t)\bigr)g
=\int_0^\infty\!\int_{\Sphere^2}
   \partial_t^\nu(K_{0,\kappa,c}-\kappa^{-1}p_{\kappa,c})(t,s)\,
   g(\cdot+s\omega)s^2\,\dd\omega\,\dd s.
\]
Moreover, \eqref{eq:J1-def} and integration by parts in the heat convolution give
\[
\bigl(J_{\kappa,c}^{(0,1)}(t)-\kappa^{-1}\nabla P_{\kappa,c}(t)\bigr)g
=-\int_0^\infty\!\int_{\Sphere^2}
 \partial_s\bigl(K_{0,\kappa,c}-\kappa^{-1}p_{\kappa,c}\bigr)(t,s)\,\omega\, g(\cdot+s\omega)s^2\,\dd\omega\,\dd s .
\]
To apply Young's convolution inequality (Lemma~\ref{cor:polar-young}), we choose \(r\) according to \eqref{eq:young-index}, so that \(3/(2r)=3/2-\sigma_{p,q}\).
For \(t\gg1\), \eqref{eq:full-radial-zero-mainDifference} with \((\ell_2,m_2)=(\ell,\nu)\) bounds the \(L^r([0,\infty),s^2\dd s)\) norm of the radial kernel in each integral by
\[
 C_r t^{-(5+\ell)/2-\nu+3/(2r)}
 = C_r t^{-\sigma_{p,q}-\ell/2-\nu-1}.
\]
This proves \eqref{eq:interior-heat-difference}. Thus, it completes the proof of Lemma \ref{prop:interior-remainder-operator-estimates}.
\end{proof}

We give the estimate of the remainder as follows.
\begin{proposition}\label{cor:linear-density-euler-data}
Let \(N\ge3\) be an integer. Assume that \(\rho_0\in H^N\cap L^1\) and \(m_0\in(H^N\cap L^1)^3\). Let \((\rho^{\mathrm L},m^{\mathrm L})\) be the solution of \eqref{eq:lin-system} with the initial data \((\rho_0,m_0)\), represented by \eqref{eq:rho-decomp}--\eqref{eq:m-wave-decomp}. Let \(\phi\) be defined by \eqref{eq:phi-derivative-form-new}, and  \(W_{\rho,\kappa,c}\), \(\mathcal W^{\sharp}_{m,\kappa,c}\) be defined by \eqref{eq:W0-kc}. Then, for each \(1<p<\infty\) and sufficiently large \(t\), the following estimates hold:
\begin{align}\label{eq:linear-density-euler-est}
&\left\|\rho^{\mathrm L}(t)-\phi(t)-\ee^{-\kappa t/2}W_{\rho,\kappa,c}(t;\rho_0,m_0)\right\|_{L^p}
\lesssim t^{-\sigma_p-1}M_0,\\
\label{eq:linear-momentum-euler-est}
&\Big\|m^{\mathrm L}(t)+\frac{c^2}{\kappa}\nabla\phi(t)
-\ee^{-\kappa t}\PP m_0-\ee^{-\kappa t/2}\mathcal W^{\sharp}_{m,\kappa,c}(t;\rho_0,m_0)
\Big\|_{L^p}
\lesssim t^{-\sigma_p-\frac32}M_0,
\end{align}
where \(\sigma_{p}:=\frac32(1-\frac{1}{p})\) and \(M_0:=\|(\rho_0,m_0)\|_{H^N\cap L^1}\).
\end{proposition}

\begin{proof}
From \eqref{eq:rho-decomp} and \eqref{eq:phi-derivative-form-new}, we obtain
\[
\rho^{\mathrm L}-\phi-\ee^{-\kappa t/2}W_{\rho,\kappa,c}(t;\rho_0,m_0)
=\bigl(J_{\kappa,c}^{(0,0)}-\kappa^{-1}P_{\kappa,c}\bigr)(\kappa\rho_0-\nabla\!\cdot m_0)+J_{\kappa,c}^{(1,0)}\rho_0.
\]
Firstly, \(\kappa\|(J_{\kappa,c}^{(0,0)}-\kappa^{-1}P_{\kappa,c})\rho_0\|_{L^p}\lesssim  t^{-\sigma_p-1}\|\rho_0\|_{L^1}\) from \eqref{eq:interior-heat-difference} with \(q=1\) and \((\nu,\ell)=(0,0)\) for \(t\gg1\).
Secondly, choosing \(q=1\) and \(r=p\) in Lemma~\ref{cor:polar-young} and applying \eqref{eq:full-radial-zero-main} with \((\ell_1,m_1)=(0,1)\), we obtain
\[
\|J_{\kappa,c}^{(1,0)}(t)\rho_0\|_{L^p}
\lesssim (1+t)^{-\frac52+\frac{3}{2p}}\|\rho_0\|_{L^1}
=(1+t)^{-\sigma_p-1}\|\rho_0\|_{L^1}.
\]
Thirdly, since the spatial derivatives commute with the scalar convolutions in the divergence term, the identity for \(\nabla J_{\kappa,c}^{(0,0)}\) following \eqref{eq:grad-S-decomp} gives
\begin{equation*}
\begin{aligned}
\bigl[J_{\kappa,c}^{(0,0)}-\kappa^{-1}P_{\kappa,c}\bigr](-\nabla\!\cdot m_0)
&=-\sum_{j=1}^3\partial_j
\Bigl[\bigl(J_{\kappa,c}^{(0,0)}-\kappa^{-1}P_{\kappa,c}\bigr)m_{0,j}\Bigr]\\
&=-\sum_{j=1}^3\Bigl[
\Bigl(\ee^{-\kappa t/2}\frac{\kappa^2t}{8c}\mathbf W_c
+J_{\kappa,c}^{(0,1)}-\kappa^{-1}\nabla P_{\kappa,c}\Bigr)m_{0,j}\Bigr]_j.
\end{aligned}
\end{equation*}
For $p \in (1,\infty)$, interpolation and Sobolev embedding give
\[
\|m_0\|_{L^p}\le \|m_0\|_{L^1}^{1/p}\|m_0\|_{L^\infty}^{1-1/p}\lesssim M_0.
\]
By Minkowski's inequality, it is easy to show that \(\|\mathbf W_c(t)f\|_{L^p}\lesssim t\|f\|_{L^p}\). Hence, one has
\[
\ee^{-\frac{\kappa t}{2}}t\Big\|\sum_{j=1}^3[\mathbf W_c(t)m_{0,j}]_j\Big\|_{L^p}
\lesssim \ee^{-\frac{\kappa t}{2}}t^2\|m_0\|_{L^p}
\lesssim  \ee^{-\frac{\kappa t}{2}}t^2 M_0.
\]
Furthermore, \eqref{eq:interior-heat-difference} with \(q=1\) and \((\nu,\ell)=(0,1)\) gives
\[
\Big\|\sum_{j=1}^3
\Bigl[(J_{\kappa,c}^{(0,1)}-\kappa^{-1}\nabla P_{\kappa,c})m_{0,j}\Bigr]_j\Big\|_{L^p}
\lesssim  t^{-\sigma_p-\frac32}\|m_0\|_{L^1}\lesssim  t^{-\sigma_p-\frac32}M_0.
\]
The above estimates give the proof of \eqref{eq:linear-density-euler-est} for \(t\gg1\).

Since \(P_{\kappa,c}(t)\) is the heat solution operator and the projection \(\QQ=\nabla\Delta^{-1}\operatorname{div}\) commutes with \(P_{\kappa,c}(t)\),  for any smooth vector field $h$, we obtain
\[
\partial_tP_{\kappa,c}(t)\QQ \,h
=\frac{c^2}{\kappa}\Delta P_{\kappa,c}(t)\QQ h = \frac{c^2}{\kappa}\Delta \QQ P_{\kappa,c}(t)h
=\frac{c^2}{\kappa}\nabla\nabla\!\cdot P_{\kappa,c}(t)h.
\]
By \eqref{eq:phi-derivative-form-new} and \eqref{eq:m-wave-decomp}, $m^{\mathrm L}$ satisfies
\[
\begin{aligned}
& m^{\mathrm L}(t)+\frac{c^2}{\kappa}\nabla\phi(t)
-\ee^{-\kappa t/2}\mathcal W^{\sharp}_{m,\kappa,c}(t;\rho_0,m_0)
-\ee^{-\kappa t}\PP m_0  \\
& {}=-c^2\Big[\big(J_{\kappa,c}^{(0,1)}(t)-\kappa^{-1} \nabla P_{\kappa,c}(t)\big)\rho_0 \Big]
+\big(J_{\kappa,c}^{(1,0)}(t)-\kappa^{-1}\partial_tP_{\kappa,c}(t)\big)\QQ m_0.
\end{aligned}
\]
The first term is bounded by \eqref{eq:interior-heat-difference} with \(q=1\) and \((\nu,\ell)=(0,1)\), that is,
\[
\left\| (J_{\kappa,c}^{(0,1)}(t)-\kappa^{-1}\nabla P_{\kappa,c}(t)) \rho_{0} \right\|_{L^p}
\lesssim  t^{-\sigma_p-3/2}\|\rho_0\|_{L^1}.
\]
The scalar difference commutes with \(\QQ\). Applying \eqref{eq:interior-heat-difference} with \(q=1\) and \((\nu,\ell)=(1,0)\) to \(m_0\) and then using the \(L^p\)-boundedness of \(\QQ\), we obtain
\[
\left\|\QQ\Big[\big(J_{\kappa,c}^{(1,0)}(t)-\kappa^{-1}\partial_tP_{\kappa,c}(t)\big)m_0\Big]\right\|_{L^p}
\lesssim  t^{-\sigma_p-2}\|m_0\|_{L^1}.
\]
Combining the above two estimates and using \(\|\rho_0\|_{L^1}+\|m_0\|_{L^1}\lesssim M_0\) proves \eqref{eq:linear-momentum-euler-est} for \(t\gg1\). This completes the proof of Proposition \ref{cor:linear-density-euler-data}.
\end{proof}

\subsection{The estimates of the nonlinear part}
In this subsection, let \((\rho,m)\) be the global solution of \eqref{eq:perturbed-euler} obtained in Theorem~\ref{thm:global-decay}. To estimate the nonlinear parts of \eqref{eq:N3-rho}--\eqref{eq:N3-m} in \(L^p\), we first use the decay estimates of Theorem~\ref{thm:global-decay} to bound the terms \(\mathcal F\) and \(\mathcal G\) defined in \eqref{eq:N4-source-structure-new}.

\begin{lemma}\label{lem:FG-source-estimates}
For all \(t\ge0\), the nonlinear terms \(\mathcal F\) and \(\mathcal G\)  satisfy
\begin{align}
\|\nabla^2 \mathcal F(t)\|_{L^1}&\lesssim(1+t)^{-\frac{5}{2}}M_0^2,\quad  \|\nabla^2\mathcal G(t)\|_{L^1}\lesssim(1+t)^{-2}M_0^2.\label{eq:G-derivatives-L1}
\end{align}
In addition, for all $t\ge 0$, one has 
\begin{align}\label{eq:FG-homogeneous-decay}
&\|(\mathcal F, \mathcal G)(t)\|_{H^{1+s_p}} \lesssim M_0^2,\quad   \|\nabla(\mathcal F,\mathcal G)(t)\|_{H^{s_p}} \lesssim (1+t)^{-\frac{5}{2}}M_0^2, \qquad 2\le p<\infty,\\[2mm]
&\|(\mathcal F, \mathcal G)(t)\|_{W^{2,p}}\lesssim M_0^2,\quad \|\nabla(\mathcal F,\mathcal G)(t)\|_{W^{1,p}} \lesssim (1+t)^{-(3-\frac1p)}M_0^2, \quad 1<p<2. \label{eq:N5-N-W1p-low-new}
\end{align}
Furthermore, we have
\begin{equation}\label{eq:FG-gradient-inputs}
\|\nabla\mathcal F(t)\|_{L^p}\lesssim (1+t)^{-\frac52}M_0^2, \qquad 1<p<\infty.
\end{equation}
\end{lemma}

\begin{proof} Applying H\"older's inequality to the pointwise bounds for \(\nabla^2\mathcal F\) and \(\nabla^2\mathcal G\) in the proof of Lemma~\ref{lem:N4-low-source-M1} and using \eqref{DecayrateofPre}, we obtain \eqref{eq:G-derivatives-L1}.


The product and composition estimates give $\mathcal F\in H^3$. Since $\bar\rho\mathcal F=m\otimes m-\rho\mathcal F$, by taking the $H^3$ norm, we have
\[
\bar\rho\|\mathcal F\|_{H^3}
\lesssim\|m\|_{H^3}^2+\|\rho\|_{H^3}\|\mathcal F\|_{H^3}.
\]
By \eqref{eq:N2-global-boundMou}, \(\|\rho(t)\|_{H^3}\) is sufficiently small. Absorbing the last term and using \eqref{DecayrateofPre}, we obtain
\[
\|\mathcal F(t)\|_{H^3}\lesssim\|m(t)\|_{H^3}^2
\lesssim(1+t)^{-\frac52}M_0^2.
\]
For the term $\mathcal G$, we have $\|\mathcal G(t)\|_{H^3}\lesssim\|\rho(t)\|_{H^3}^2\lesssim M_0^2$. The chain rule gives
\[
\begin{aligned}
\|\nabla^3\mathcal G\|_{L^2}
&\lesssim\|\rho\|_{L^\infty}\|\nabla^3\rho\|_{L^2}
 +\|\nabla\rho\|_{L^\infty}\|\nabla^2\rho\|_{L^2}\\
&\quad+\|\nabla\rho\|_{L^\infty}^2\|\nabla\rho\|_{L^2}
\lesssim(1+t)^{-5/2}M_0^2.
\end{aligned}
\]

If $p\geq 2$, then $1+s_p<5/2<3$ and $s_p<3/2<2$. Using the preceding bounds, \eqref{eq:N4-M1-N-L2}, \eqref{eq:N4-M1-closed}, and Sobolev embedding, we obtain
\begin{align*}
&\|(\mathcal F, \mathcal G)(t)\|_{H^{1+s_p}} \lesssim \|(\mathcal F, \mathcal G)(t)\|_{H^3}\lesssim  M_0^2,\\
&  \|\nabla(\mathcal F,\mathcal G)(t)\|_{H^{s_p}} \lesssim \|\nabla(\mathcal F,\mathcal G)(t)\|_{H^2}  \lesssim (1+t)^{-\frac{5}{2}}M_0^2.
 \end{align*}
These bounds imply the estimate \eqref{eq:FG-homogeneous-decay}.

If $1<p<2$, interpolation gives
\[
\begin{aligned}
\|(\mathcal F,\mathcal G)(t)\|_{W^{2,p}}
&\lesssim\|(\mathcal F,\mathcal G)(t)\|_{W^{2,1}}^{\frac2p-1}
\|(\mathcal F,\mathcal G)(t)\|_{H^2}^{2-\frac2p}
\lesssim M_0^2,
\end{aligned}
\]
and
\[
\begin{aligned}
\|\nabla(\mathcal F,\mathcal G)(t)\|_{W^{1,p}}
&\lesssim\|\nabla(\mathcal F,\mathcal G)(t)\|_{W^{1,1}}^{\frac2p-1}
\|\nabla(\mathcal F,\mathcal G)(t)\|_{H^1}^{2-\frac2p}\\
&\lesssim(1+t)^{-2(\frac2p-1)-(\frac 52)(2-\frac2p)}M_0^2\\
& =(1+t)^{-(3-\frac1p)}M_0^2.
\end{aligned}
\]
These bounds imply the estimate \eqref{eq:N5-N-W1p-low-new}.

Finally, by \eqref{eq:N4-M1-FG-L1}, \eqref{eq:N4-M1-closed}, and the above \(H^3\) bound on \(\mathcal F\), we obtain, for \(1<p<\infty\),

\[
\|\nabla\mathcal F(t)\|_{L^p}
\le \|\nabla\mathcal F(t)\|_{L^1}^{1/p}
    \|\nabla\mathcal F(t)\|_{L^\infty}^{1-1/p}
\lesssim (1+t)^{-5/2}M_0^2.
\]
This proves \eqref{eq:FG-gradient-inputs} and completes the proof.
\end{proof}

Combining Lemma~\ref{lem:FG-source-estimates} with the linear operator estimates, we obtain the following \(L^p\) decay estimates for \(\rho^{\mathrm{NL}}\) and \(m^{\mathrm{NL}}\).

\begin{proposition}\label{prop:N5-nonlinear-remainder}
Let \((\rho,m)\) be the global solution of \eqref{eq:perturbed-euler} obtained in Theorem~\ref{thm:global-decay}. Then, for all \(t\ge0\) and every fixed \(1<p<\infty\), the nonlinear contributions satisfy
\begin{equation}\label{eq:N5-nonlinear-remainder}
\|\rho^{\mathrm{NL}}(t)\|_{L^p}+\|m^{\mathrm{NL}}(t)\|_{L^p}
\lesssim (1+t)^{-\sigma_p-1}M_0^2.
\end{equation}
Moreover, the nonlinear momentum satisfies
\begin{equation}\label{eq:N5-m-nl-little-o}
\|m^{\mathrm{NL}}(t)\|_{L^p}=o(t^{-\sigma_p-1}),\qquad t\to\infty.
\end{equation}
\end{proposition}

\begin{proof} We first give the estimate of $\rho^{\mathrm{NL}}$. On \(0\le s\le t/2\), we place both spatial derivatives on \(S_{\kappa,c}(t-s)\) to use the kernel decay. On \(t/2\le s\le t\), we leave one derivative on the source to use its faster decay.
\begin{align*}
\rho^{\mathrm{NL}} =& -\int_0^tS_{\kappa,c}(t-s)\nabla\!\cdot\mathcal N(\rho,m)(s)\,\dd s\\
=&\int_0^{t/2} \Big[ \nabla\!\cdot\Big(\nabla\!\cdot\big(S_{\kappa,c}(t-s)\mathcal F(s)\big)\Big)+\Delta S_{\kappa,c}(t-s)\mathcal G(s)\Big]\dd s \\
& \quad +\int_{t/2}^t\nabla S_{\kappa,c}(t-s)\cdot\Big(\nabla\!\cdot\mathcal F(s)+\nabla\mathcal G(s)\Big)\dd s\\
=:& I_1+I_2.
\end{align*}
For $p\ge2$, when $0\le s\le \frac{t}{2}$, we have $1+t-s \sim 1+t$. Applying \eqref{eq:scalar-high-p-unified} with $(\ell,\nu,q)=(2,0,1)$ gives
\begin{equation}\label{EstimateI1}
\begin{aligned}
\left\|I_1\right\|_{L^p}
&\lesssim \int_0^{t/2}\|\Big[\nabla\!\cdot\Big(\nabla\!\cdot\big(S_{\kappa,c}(t-s)\mathcal F(s)\big)\Big)+\Delta S_{\kappa,c}(t-s)\mathcal G(s) \Big]\|_{L^p}\dd s\\
&\lesssim \int_0^{t/2}\Big[(1+t-s)^{-\sigma_p-1}
 \|(\mathcal F,\mathcal G)(s)\|_{L^1}+ e^{-\theta(t-s)}
 \|(\mathcal F, \mathcal G)(s)\|_{H^{1+s_p}}\Big]\dd s\\
&\lesssim  M_0^2\int_0^{t/2}
 \left[(1+t-s)^{-\sigma_p-1}(1+s)^{-3/2}+e^{-\theta(t-s)}\right]\dd s\\
&\lesssim (1+t)^{-\sigma_p-1}M_0^2,
\end{aligned}
\end{equation}
where we use \eqref{eq:N4-M1-FG-L1}, \eqref{eq:N4-M1-gradFG-L1}, \eqref{eq:N4-M1-closed}, and \eqref{eq:FG-homogeneous-decay}.

When $\frac{t}{2}\leq s \leq t $, we have $1+s \sim 1+t$. By \eqref{eq:scalar-high-p-unified} with $(\ell,\nu,q)=(1,0,2)$ and \eqref{eq:FG-homogeneous-decay}, we obtain
\begin{equation}\label{EstimateI2}
\begin{aligned}
\left\|I_2 \right\|_{L^p}
&\lesssim \int_{t/2}^t\|\nabla S_{\kappa,c}(t-s) \cdot\Big(\nabla\!\cdot\mathcal F(s)+\nabla\mathcal G(s)\Big)\|_{L^p}\dd s\\
&\lesssim \int_{t/2}^t\Big[(1+t-s)^{-\sigma_{p,2}-\frac12}
 \|\nabla(\mathcal F,\mathcal G)(s)\|_{L^2} + e^{-\theta(t-s)}
 \|\nabla(\mathcal F,\mathcal G)(s)\|_{H^{s_p}}\Big]\dd s\\
&\lesssim  M_0^2\int_{t/2}^t \Big[(1+t-s)^{-\frac54+\frac{3}{2p}}(1+s)^{-\frac52} + e^{-\theta(t-s)}(1+s)^{-\frac52}\Big]\dd s\\
&\lesssim M_0^2(1+t)^{\frac{3}{2p}}\int_{t/2}^t(1+t-s)^{-\frac54}(1+s)^{-\frac52}\dd s \lesssim (1+t)^{-\sigma_p-1}M_0^2.
\end{aligned}
\end{equation}
For $1<p<2$, we apply \eqref{eq:scalar-low-p-unified} with $(\ell,\nu)=(2,0)$, using the same $L^1$ input and the $W^{2,p}$ bound \eqref{eq:N5-N-W1p-low-new} for the exponential term. This gives
\begin{equation}\label{EstimateI1LE2}
\begin{aligned}
\left\|I_1\right\|_{L^p} &\lesssim \int_0^{t/2}\Big[(1+t-s)^{-\sigma_p-1}
 \|(\mathcal F,\mathcal G)(s)\|_{L^1}+ e^{-\theta(t-s)}
 \|(\mathcal F, \mathcal G)(s)\|_{W^{2,p}}\Big]\dd s\\
 & \lesssim (1+t)^{-\sigma_p-1}M_0^2.
\end{aligned}
\end{equation}
Combining \eqref{eq:scalar-low-p-unified} for $(\ell,\nu)=(1,0)$ with \eqref{eq:N4-M1-FG-L1}, \eqref{eq:N4-M1-gradFG-L1} and \eqref{eq:N5-N-W1p-low-new}, we obtain
\[
\begin{aligned}
\left\|I_2 \right\|_{L^p}
&\lesssim \int_{t/2}^t \Big[ (1+t-s)^{-\sigma_p-\frac12}
 \|(\nabla\!\cdot\mathcal F+\nabla\mathcal G)(s)\|_{L^1} \\
 & \qquad + e^{-\theta(t-s)}
 \|(\nabla\!\cdot\mathcal F+\nabla\mathcal G)(s)\|_{W^{1,p}}\Big]\dd s\\
&\lesssim  M_0^2\int_{t/2}^t\Big[ (1+t-s)^{-\sigma_p-\frac12}(1+s)^{-2}+ e^{-\theta(t-s)}(1+s)^{-(3-\frac1p)}\Big]\dd s\\
&\lesssim (1+t)^{-\sigma_p-1}M_0^2.
\end{aligned}
\]
Here $0<\sigma_p<\frac34$ for $1<p<2$, and
\[
\int_{t/2}^t(1+t-s)^{-\sigma_p-\frac12}\dd s
\le (1+t)^{1-\sigma_p}\int_{t/2}^t(1+t-s)^{-\frac32}\dd s
\lesssim (1+t)^{1-\sigma_p}.
\]
Moreover, $3-1/p>2>\sigma_p+1$. Thus,
\begin{equation}\label{eq:N-density-allp}
\|\rho^{\mathrm{NL}}(t)\|_{L^p}\lesssim (1+t)^{-\sigma_p-1}M_0^2,\qquad {\rm for~all}~1< p<\infty.
\end{equation}

We next consider the nonlinear momentum term, which can be written as
\[
\begin{aligned}
m^{\mathrm{NL}}=& -\int_0^t \Big[ \ee^{-\kappa(t-s)}\PP\nabla\!\cdot\mathcal F(s)+ \partial_tS_{\kappa,c}(t-s)
\QQ \bigl(\nabla\!\cdot\mathcal F+\nabla\mathcal G\bigr)(s)\Big]\,\dd s \\
=& -\int_0^t  \ee^{-\kappa(t-s)}\PP\nabla\!\cdot\mathcal F(s) \dd s \\
&\quad - \int_0^{t/2} \Big[\QQ\nabla\!\cdot\big(\partial_tS_{\kappa,c}(t-s)\mathcal F(s)\big)
+\nabla\partial_tS_{\kappa,c}(t-s)\mathcal G(s)\Big]\dd s \\
&\quad - \int_{t/2}^t \partial_tS_{\kappa,c}(t-s)
\QQ \bigl(\nabla\!\cdot\mathcal F+\nabla\mathcal G\bigr)(s)\,\dd s \\
=:& {II}_1+{II}_2+{II}_3.
\end{aligned}
\]

By \eqref{eq:N3-m}, \eqref{eq:N4-divN-new}, \eqref{eq:FG-gradient-inputs}, and the $L^p$-boundedness of $\PP$, we obtain
\[
\begin{aligned}
\left\| {II}_1 \right\|_{L^p}
\lesssim \int_0^t e^{-\kappa(t-s)}\|\nabla\mathcal F(s)\|_{L^p}\dd s \lesssim (1+t)^{-\frac52}M_0^2.
\end{aligned}
\]
For $p\ge2$, since $\QQ$ is bounded on $L^p$, the estimate \eqref{eq:scalar-high-p-unified} with $(\ell,\nu,q)=(1,1,1)$ gives
\[
\begin{aligned}
\left\|{II}_2 \right\|_{L^p}
&\lesssim \int_0^{t/2}\Big[\|\nabla\partial_tS_{\kappa,c}(t-s)\mathcal F(s)\|_{L^p}+\|\nabla\partial_tS_{\kappa,c}(t-s)\mathcal G(s)\|_{L^p}\Big]\dd s\\
&\lesssim \int_0^{t/2}\Big[(1+t-s)^{-\sigma_p-\frac32}
 \|(\mathcal F,\mathcal G)(s)\|_{L^1}+ e^{-\theta(t-s)}
\|\bigl(\mathcal F,\mathcal G\bigr)(s)\|_{H^{1+s_p}} \Big]\dd s\\
&\lesssim  M_0^2\int_0^{t/2}\Big[(1+t-s)^{-\sigma_p-\frac32}(1+s)^{-\frac32} + e^{-\theta(t-s)}\Big]\dd s\\
&\lesssim (1+t)^{-\sigma_p-\frac32}M_0^2,
\end{aligned}
\]
where we use \eqref{eq:N4-M1-FG-L1}, \eqref{eq:N4-M1-gradFG-L1}, \eqref{eq:N4-M1-closed}, and \eqref{eq:FG-homogeneous-decay}.

We have $1+s\sim1+t$ and $1\le1+t-s\le1+t$ when $\frac t2\le s\le t$, $-\frac12+\frac{3}{2p}<0$ when $p>3$ and $-\frac12+\frac{3}{2p}\ge 0$ when $2\le p\le 3$. By \eqref{eq:scalar-high-p-unified} with $(\ell,\nu,q)=(0,1,2)$ and \eqref{eq:FG-homogeneous-decay}, we obtain

\[
\begin{aligned}
\left\|{II}_3 \right\|_{L^p}
&\lesssim \int_{t/2}^t\Big[(1+t-s)^{-\sigma_{p,2}-1}
 \|\nabla(\mathcal F,\mathcal G)(s)\|_{L^2} + e^{-\theta(t-s)}
 \|\nabla(\mathcal F,\mathcal G)(s)\|_{H^{s_p}}\Big]\dd s\\
&\lesssim  M_0^2\int_{t/2}^t \Big[(1+t-s)^{-\frac74+\frac{3}{2p}}(1+s)^{-\frac52}+ e^{-\theta(t-s)}(1+s)^{-\frac52}\Big]\dd s\\
&\lesssim M_0^2 \left\{\begin{array}{lll} (1+t)^{-\frac52}\le (1+t)^{-\sigma_p-1-\frac{3}{2p}} & p>3 \\[2mm]
 (1+t)^{-\frac52+\frac{3}{2p}-\frac12}=(1+t)^{-\sigma_p-\frac32}& 2\le p\le 3.
 \end{array}\right.
\end{aligned}
\]

\Needspace{4\baselineskip}

For $1<p<2$, we use \eqref{eq:scalar-low-p-unified} with $(\ell,\nu)=(1,1)$ and the uniform $W^{2,p}$ bound \eqref{eq:N5-N-W1p-low-new} in place of $H^{1+s_p}$ to obtain the same bound for $II_2$:
\[
\begin{aligned}
\left\|{II}_2 \right\|_{L^p}
& \lesssim \int_0^{t/2}\Big[(1+t-s)^{-\sigma_p-\frac32}
 \|(\mathcal F,\mathcal G)(s)\|_{L^1}+ e^{-\theta(t-s)}
\|\bigl(\mathcal F,\mathcal G\bigr)(s)\|_{W^{2,p}} \Big]\dd s\\
&\lesssim  M_0^2\int_0^{t/2}\Big[(1+t-s)^{-\sigma_p-\frac32}(1+s)^{-\frac32} + e^{-\theta(t-s)}\Big]\dd s\\
&\lesssim (1+t)^{-\sigma_p-\frac32}M_0^2.
\end{aligned}
\]
Furthermore, by \eqref{eq:scalar-low-p-unified} with $(\ell,\nu)=(0,1)$, the estimates \eqref{eq:N4-M1-FG-L1}, \eqref{eq:N4-M1-gradFG-L1}, \eqref{eq:G-derivatives-L1} and \eqref{eq:N5-N-W1p-low-new} give
\[
\begin{aligned}
\left\|{II}_3\right\|_{L^p}
&\lesssim \int_{t/2}^t\|\partial_tS_{\kappa,c}(t-s)\nabla(\mathcal F,\mathcal G)(s)\|_{L^p}\dd s\\
&\lesssim  \int_{t/2}^t\Big[(1+t-s)^{-\sigma_p-1}\|\nabla(\mathcal F,\mathcal G)(s)\|_{L^1}+ e^{-\theta(t-s)}
 \|\nabla(\mathcal F,\mathcal G)(s)\|_{W^{1,p}}\Big]\dd s\\
&\lesssim  M_0^2\int_{t/2}^t\Big[(1+t-s)^{-\sigma_p-1}(1+s)^{-2}+ e^{-\theta(t-s)}(1+s)^{-(3-1/p)}\Big]\dd s\\
&\lesssim (1+t)^{-2}M_0^2,
\end{aligned}
\]
since $\sigma_p+1>1$ and $3-1/p>2$. These estimates prove
\begin{equation}\label{eq:N-momentum-refined-allp}
\|m^{\mathrm{NL}}(t)\|_{L^p}\lesssim
\begin{cases}
\bigl((1+t)^{-\sigma_p-\frac32}+(1+t)^{-\sigma_p-1-\frac{3}{2p}}\bigr)M_0^2,&2\le p<\infty,\\[2mm]
\bigl((1+t)^{-\sigma_p-\frac32}+(1+t)^{-\sigma_p-1-\frac{1}{2}(\frac{3}{p}-1) }\bigr)M_0^2,&1<p<2.
\end{cases}
\end{equation}
Thus, the estimates \eqref{eq:N-density-allp}--\eqref{eq:N-momentum-refined-allp} yield \eqref{eq:N5-nonlinear-remainder}--\eqref{eq:N5-m-nl-little-o}. This completes the proof of Proposition \ref{prop:N5-nonlinear-remainder}.
\end{proof}

With the estimates of Propositions~\ref{cor:linear-density-euler-data} and~\ref{prop:N5-nonlinear-remainder} in hand, we derive the asymptotic behavior of the solution to \eqref{eq:perturbed-euler} in the following.

\begin{proof}[Proof of Theorem~\ref{thm:nonlinear-profile-remainder}]
 The decompositions \eqref{eq:N3-rho}--\eqref{eq:N3-m}
 give
 \[
\rho -\phi-\ee^{-\frac{\kappa t}{2}}W_{\rho,\kappa,c}=\bigl(\rho^{\mathrm L}-\phi-\ee^{-\frac{\kappa t}{2}}W_{\rho,\kappa,c}\bigr)+ \rho^{\mathrm {NL}},\]
and
\[
m+\tfrac{c^2}{\kappa}\nabla\phi
 -\ee^{-\frac{\kappa t}{2}}\mathcal W^{\sharp}_{m,\kappa,c}-\ee^{-\kappa t}\PP m_0 =\bigl(m^{\mathrm L}+\tfrac{c^2}{\kappa}\nabla\phi
 -\ee^{-\frac{\kappa t}{2}}\mathcal W^{\sharp}_{m,\kappa,c}-\ee^{-\kappa t}\PP m_0\bigr) +m^{\mathrm{NL}}.
  \]
For \(t\gg1\), Propositions~\ref{cor:linear-density-euler-data} and~\ref{prop:N5-nonlinear-remainder}, together with the smallness of $M_0$, give
\[
\begin{aligned}
\bigl\|\rho -\phi-\ee^{-\frac{\kappa t}{2}}W_{\rho,\kappa,c} \bigr\|_{L^p} &\lesssim  \bigl\|\rho^{\mathrm L} -\phi-\ee^{-\frac{\kappa t}{2}}W_{\rho,\kappa,c} \bigr\|_{L^p}  +\bigl\|\rho^{\mathrm{NL}} \bigr\|_{L^p} \\
& \lesssim  (1+t)^{-\sigma_p-1} M_0,
\end{aligned}
\]
and
\[
\begin{aligned}
&\Bigl\|m+\tfrac{c^2}{\kappa}\nabla\phi
 -\ee^{-\frac{\kappa t}{2}}\mathcal W^{\sharp}_{m,\kappa,c}-\ee^{-\kappa t}\PP m_0\Bigr\|_{L^p}\\
&\quad\lesssim  \Bigl\|m^{\mathrm L}+\tfrac{c^2}{\kappa}\nabla\phi
 -\ee^{-\frac{\kappa t}{2}}\mathcal W^{\sharp}_{m,\kappa,c}-\ee^{-\kappa t}\PP m_0\Bigr\|_{L^p} + \bigl\|m^{\mathrm{NL}} \bigr\|_{L^p}\\
&\quad\lesssim  (1+t)^{-\sigma_p-\frac32}M_0+ (1+t)^{-\sigma_p-1}M_0^2  \lesssim  (1+t)^{-\sigma_p-1}M_0.
\end{aligned}
\]
These estimates prove \eqref{eq:N5-main-rho-new}--\eqref{eq:N5-main-m-new} for $t\gg1$. Moreover, \eqref{eq:N-momentum-refined-allp} gives $\|m^{\mathrm{NL}}(t)\|_{L^p}=o(t^{-\sigma_p-1})$ for $1<p<\infty$. Together with \eqref{eq:linear-momentum-euler-est}, this yields
$\Bigl\|m+\tfrac{c^2}{\kappa}\nabla\phi
 -\ee^{-\frac{\kappa t}{2}}\mathcal W^{\sharp}_{m,\kappa,c}-\ee^{-\kappa t}\PP m_0\Bigr\|_{L^p} =o(t^{-\sigma_p-1}).$

Fix \(T\ge1\) so that the large-time bounds apply for \(t\ge T\). For \(0<t\le T\), \eqref{eq:J0-def}, \eqref{eq:J1-def}, Lemma~\ref{cor:polar-young}, and \eqref{eq:full-radial-zero-main} with \((\ell_1,m_1)=(0,0),(0,1),(1,0)\) give
\[
\|J_{\kappa,c}^{(0,0)}(t)g\|_{L^p}+\|J_{\kappa,c}^{(1,0)}(t)g\|_{L^p}+\|J_{\kappa,c}^{(0,1)}(t)g\|_{L^p}
\lesssim \|g\|_{L^1}.
\]
Suppressing the arguments of the wave profiles, we obtain from \eqref{eq:rho-decomp}, the identity for $\nabla J_{\kappa,c}^{(0,0)}$ used above, and the heat kernel bounds for \eqref{eq:phi-derivative-form-new},
\[
\begin{aligned}
&\bigl\|\rho^{\mathrm L}-\phi-\ee^{-\frac{\kappa t}{2}}W_{\rho,\kappa,c}\bigr\|_{L^p}\\
&\quad\lesssim  (1+t^{-\sigma_p})\|\rho_0\|_{L^1}
 +(1+t^{-\sigma_p-\frac12})\|m_0\|_{L^1}
 +t^2\ee^{-\frac{\kappa t}{2}}\|m_0\|_{L^p}\\
&\quad\lesssim_T t^{-\sigma_p-\frac12}M_0 .
\end{aligned}
\]
Using \eqref{eq:m-wave-decomp} and \(J_{\kappa,c}^{(1,0)}\QQ m_0=\QQ J_{\kappa,c}^{(1,0)}m_0\), with \(\QQ\) bounded on \(L^p\), gives
\[
\begin{aligned}
&\Bigl\|m^{\mathrm L}+\tfrac{c^2}{\kappa}\nabla\phi
 -\ee^{-\frac{\kappa t}{2}}\mathcal W^{\sharp}_{m,\kappa,c}-\ee^{-\kappa t}\PP m_0\Bigr\|_{L^p}\\
&\quad\lesssim  (1+t^{-\sigma_p-\frac12})\|\rho_0\|_{L^1}
 +(1+t^{-\sigma_p-1})\|m_0\|_{L^1}
 \lesssim_T t^{-\sigma_p-1}M_0 .
\end{aligned}
\]
Since \(t^{1/2}\le T^{1/2}\) on this interval, combining the two estimates with \eqref{eq:N5-nonlinear-remainder} gives \eqref{eq:N5-main-rho-new}--\eqref{eq:N5-main-m-new} for \(0<t\le T\).
This completes the proof of Theorem~\ref{thm:nonlinear-profile-remainder}.
\end{proof}

\section{Optimal decay}\label{subsec:N5-optimal-decay}

To obtain the optimal decay rates of the solution $(\rho,m)$ to \eqref{eq:perturbed-euler}, we introduce the following lemma, which gives the leading asymptotic behavior of the heat evolution and its gradient.

\begin{lemma}\label{lem:N5-heat-mass-asymp}
Let \(1\le p<\infty\). Let $P_{\kappa,c}$ be the solution operator of the heat equation \eqref{eq:euler-heat-profile}, with heat kernel $p_{\kappa,c}$ defined in \eqref{eq:heat-kernel}. Suppose that \(f\in L^1(\RR^3)\), and set \(\Theta_f:=\int_{\RR^3}f(x)\,\dd x\). Then, for \(k=0,1\), we have
\begin{equation}\label{eq:N5-heat-mass-asymp}
\|\nabla^k P_{\kappa,c}(t)f-\Theta_f\nabla^k p_{\kappa,c}(t,\cdot)\|_{L^p}
=o(t^{-\sigma_p-k/2}),\qquad t\to\infty.
\end{equation}
\end{lemma}

\begin{proof}
By scaling, the heat kernel satisfies \(p_{\kappa,c}(t,x)=t^{-3/2}p_{\kappa,c}(1,x/\sqrt t)\). For every integer \(j\ge0\), we have
\[
\|\nabla^j p_{\kappa,c}(t,\cdot)\|_{L^p}
=t^{-\sigma_p-\frac{j}{2}}\|\nabla^j p_{\kappa,c}(1,\cdot)\|_{L^p}.
\]
For a fixed \(y\in\RR^3\), setting \(x=\sqrt t\,z\), so that \(\dd x=t^{3/2}\dd z\), gives
\begingroup
\begin{equation}\label{eq:N5-heat-shift-scaling}
\begin{aligned}
&t^{\sigma_p+j/2}\|\nabla^jp_{\kappa,c}(t,\cdot-y)-\nabla^jp_{\kappa,c}(t,\cdot)\|_{L^p_x}\\
&\quad=t^{\sigma_p-3/2+3/(2p)}
 \left(\int_{\RR^3}\left|\nabla^jp_{\kappa,c}\!\left(1,z-\frac{y}{\sqrt t}\right)
                    -\nabla^jp_{\kappa,c}(1,z)\right|^p\dd z\right)^{1/p}\\
&\quad=\left\|\nabla^jp_{\kappa,c}\!\left(1,\cdot-\frac{y}{\sqrt t}\right)
             -\nabla^jp_{\kappa,c}(1,\cdot)\right\|_{L^p}.
\end{aligned}
\end{equation}
\endgroup
Thus, for \(k=0,1\), Minkowski's inequality yields
\[
\begin{aligned}
&t^{\sigma_p+\frac{k}{2}}\|\nabla^k P_{\kappa,c}(t)f-\Theta_f\nabla^k p_{\kappa,c}(t,\cdot)\|_{L^p}\\
&{}=t^{\sigma_p+\frac{k}{2}}
\left\|\int_{\RR^3}\bigl[\nabla^kp_{\kappa,c}(t,\cdot-y)
-\nabla^kp_{\kappa,c}(t,\cdot)\bigr]f(y)\,\dd y\right\|_{L^p}\\
&{}\le\int_{\RR^3}t^{\sigma_p+k/2}
\left\|\nabla^kp_{\kappa,c}(t,\cdot-y)-\nabla^kp_{\kappa,c}(t,\cdot)\right\|_{L^p}|f(y)|\,\dd y.
\end{aligned}
\]
For each fixed \(y\), the integrand tends to zero as \(t\to\infty\) by \eqref{eq:N5-heat-shift-scaling} and translation continuity in \(L^p\). Furthermore, it is bounded by \(2\|\nabla^kp_{\kappa,c}(1,\cdot)\|_{L^p}|f(y)|\). The dominated convergence theorem proves \eqref{eq:N5-heat-mass-asymp}.
\end{proof}

\Needspace{8\baselineskip}
We next give the mass and first-moment asymptotics for \(\phi\) in \eqref{eq:phi-derivative-form-new} and its gradient.

\begin{lemma}\label{lem:N5-heat-first-moment}
Let \(1<p<\infty\), \(\rho_0\in L^1(\RR^3)\), and \(m_0\in(L^1(\RR^3))^3\). Let \(\phi\) be given by \eqref{eq:phi-derivative-form-new}, with \(\Theta\) as defined in Theorem~\ref{thm:optimal-decay}.

\textup{(1)} For \(k=0,1\), we have
\begin{equation}\label{eq:N5-vanishing-phi-zero-moment-proof}
\left\|\nabla^k\bigl[\phi(t,\cdot)-\Theta p_{\kappa,c}(t,\cdot)\bigr]\right\|_{L^p}
=o(t^{-\sigma_p-\frac{k}{2}})\qquad\text{as }t\to\infty.
\end{equation}

\textup{(2)} Assume further that \(\rho_0\in L^{1,1}(\RR^3)\), and let \(b_*\) be defined as in Theorem~\ref{thm:optimal-decay}. Then, for \(k=0,1\), we have
\begin{equation}\label{eq:N5-vanishing-phi-first-moment-proof}
\left\|\nabla^k\bigl[\phi(t,\cdot)-\Theta p_{\kappa,c}(t,\cdot)
+(b_*\cdot\nabla)p_{\kappa,c}(t,\cdot)\bigr]\right\|_{L^p}
=o(t^{-\sigma_p-\frac{k+1}{2}})\qquad\text{as }t\to\infty.
\end{equation}
\end{lemma}

\begin{proof}
\textup{(1)} By Lemma~\ref{lem:N5-heat-mass-asymp} and Young's inequality, for \(k=0,1\), we obtain
\[
\begin{aligned}
&\|\nabla^k\bigl[\phi(t)-\Theta p_{\kappa,c}(t)\bigr]\|_{L^p}\\
&{}\le\|\nabla^k\bigl[P_{\kappa,c}(t)\rho_0-\Theta p_{\kappa,c}(t)\bigr]\|_{L^p}
+\kappa^{-1}\|\nabla^k\nabla\!\cdot P_{\kappa,c}(t)m_0\|_{L^p}\\
&{}\le\|\nabla^k\bigl[P_{\kappa,c}(t)\rho_0-\Theta p_{\kappa,c}(t)\bigr]\|_{L^p}
+Ct^{-\sigma_p-\frac{k+1}{2}}\|m_0\|_{L^1}\\
&{}=o(t^{-\sigma_p-\frac{k}{2}}).
\end{aligned}
\]
This proves \eqref{eq:N5-vanishing-phi-zero-moment-proof}.

\textup{(2)} From the definitions of \(\phi\), \(\Theta\), and \(b_*\), we obtain
\[
\begin{aligned}
&\nabla^k\bigl[\phi(t,\cdot)-\Theta p_{\kappa,c}(t,\cdot)
+(b_*\cdot\nabla)p_{\kappa,c}(t,\cdot)\bigr]\\
&{}=\int_{\RR^3}\nabla^k\bigl[p_{\kappa,c}(t,\cdot-y)-p_{\kappa,c}(t,\cdot)
+(y\cdot\nabla)p_{\kappa,c}(t,\cdot)\bigr]\rho_0(y)\,\dd y\\
&\qquad-\frac1\kappa\int_{\RR^3}
\bigl(m_0(y)\cdot\nabla\bigr)\nabla^k
\bigl[p_{\kappa,c}(t,\cdot-y)-p_{\kappa,c}(t,\cdot)\bigr]\,\dd y.
\end{aligned}
\]
For a smooth function \(g\), we have
\[
g(\cdot-y)-g(\cdot)+(y\cdot\nabla)g(\cdot)
=-\int_0^1(y\cdot\nabla)\bigl[g(\cdot-\tau y)-g(\cdot)\bigr]\,\dd\tau.
\]
For each fixed \(y\in\RR^3\), applying this identity to \(g=\nabla^kp_{\kappa,c}(t,\cdot)\), with \(k=0,1\), and using heat-kernel scaling and translation continuity gives
\[
t^{\sigma_p+\frac{k+1}{2}}
\left\|\nabla^k\bigl[p_{\kappa,c}(t,\cdot-y)-p_{\kappa,c}(t,\cdot)
+(y\cdot\nabla)p_{\kappa,c}(t,\cdot)\bigr]\right\|_{L^p}
\longrightarrow0\qquad\text{as }t\to\infty,
\]
and
\[
\begin{aligned}
&t^{\sigma_p+\frac{k+1}{2}}
\|\nabla^{k+1}p_{\kappa,c}(t,\cdot-y)-\nabla^{k+1}p_{\kappa,c}(t,\cdot)\|_{L^p}\\
&{}=\left\|\nabla^{k+1}p_{\kappa,c}\!\left(1,\cdot-\frac{y}{\sqrt t}\right)
-\nabla^{k+1}p_{\kappa,c}(1,\cdot)\right\|_{L^p}
\longrightarrow0\qquad\text{as }t\to\infty.
\end{aligned}
\]
Moreover, we have
\[
\begin{aligned}
&t^{\sigma_p+\frac{k+1}{2}}
\left\|\int_{\RR^3}\nabla^k\bigl[p_{\kappa,c}(t,\cdot-y)-p_{\kappa,c}(t,\cdot)
+(y\cdot\nabla)p_{\kappa,c}(t,\cdot)\bigr]\rho_0(y)\,\dd y\right\|_{L^p}\\
&{}\lesssim\int_0^1\int_{\RR^3}t^{\sigma_p+\frac{k+1}{2}}
\|\nabla^{k+1}p_{\kappa,c}(t,\cdot-\tau y)-\nabla^{k+1}p_{\kappa,c}(t,\cdot)\|_{L^p}
|y|\,|\rho_0(y)|\,\dd y\,\dd\tau\\
&{}\lesssim\int_{\RR^3}|y|\,|\rho_0(y)|\,\dd y,
\end{aligned}
\]
and
\[
\begin{aligned}
&t^{\sigma_p+\frac{k+1}{2}}
\left\|\int_{\RR^3}\bigl(m_0(y)\cdot\nabla\bigr)\nabla^k
\bigl[p_{\kappa,c}(t,\cdot-y)-p_{\kappa,c}(t,\cdot)\bigr]\,\dd y\right\|_{L^p}\\
&{}\lesssim\int_{\RR^3}t^{\sigma_p+\frac{k+1}{2}}
\|\nabla^{k+1}p_{\kappa,c}(t,\cdot-y)-\nabla^{k+1}p_{\kappa,c}(t,\cdot)\|_{L^p}
|m_0(y)|\,\dd y
\lesssim\|m_0\|_{L^1}.
\end{aligned}
\]
The integrable bounds \(C|y||\rho_0(y)|\) and \(C|m_0(y)|\) allow us to apply the dominated convergence theorem, proving \eqref{eq:N5-vanishing-phi-first-moment-proof}.
\end{proof}

\begin{proof}[Proof of Theorem~\ref{thm:optimal-decay}]
By Theorem~\ref{thm:nonlinear-profile-remainder}, for \(t\ge1\), we have
\[
\bigl\|\rho-\phi-\ee^{-\frac{\kappa t}{2}}W_{\rho,\kappa,c}\bigr\|_{L^p}
\lesssim(1+t)^{-\sigma_p-1}M_0,
\]
and
\[
\left\|m+\frac{c^2}{\kappa}\nabla\phi
-\ee^{-\frac{\kappa t}{2}}\mathcal W^{\sharp}_{m,\kappa,c}-\ee^{-\kappa t}\PP m_0\right\|_{L^p}
=o(t^{-\sigma_p-1})\qquad\text{as }t\to\infty.
\]
Fix \(1<p<\infty\). Applying Minkowski's inequality to the spherical means in \eqref{eq:vectorWc-def} and using the \(L^p\)-boundedness of \(\PP\) and \(\QQ\), we obtain from the wave profiles in \eqref{eq:W0-kc}, for every \(\ell>0\),
\begin{equation}\label{eq:N5-wave-profile-algebraic-bound}
\begin{aligned}
&\|\ee^{-\kappa t/2}W_{\rho,\kappa,c}(t;\rho_0,m_0)\|_{L^p}
+\|\ee^{-\kappa t/2}\mathcal W^\sharp_{m,\kappa,c}(t;\rho_0,m_0)\|_{L^p}\\
&\qquad+\|\ee^{-\kappa t}\PP m_0\|_{L^p}
\lesssim_{\ell}(1+t)^{-\ell}\|(\rho_0,m_0)\|_{W^{1,p}}.
\end{aligned}
\end{equation}
Here the spherical means and the Helmholtz projections commute with spatial derivatives.
Taking \(\ell>\sigma_p+1\) in \eqref{eq:N5-wave-profile-algebraic-bound} and combining this bound with the preceding estimates for the density and momentum remainders, we obtain
\begin{equation}\label{eq:N5-full-to-heat}
\begin{aligned}
\|\rho(t)-\phi(t)\|_{L^p}
&\lesssim(1+t)^{-\sigma_p-1}\bigl(M_0+\|(\rho_0,m_0)\|_{W^{1,p}}\bigr),\qquad t\ge1,\\
\left\|m(t)+\frac{c^2}{\kappa}\nabla\phi(t)\right\|_{L^p}
&=o(t^{-\sigma_p-1})\qquad\text{as }t\to\infty.
\end{aligned}
\end{equation}

\textup{(i)} From \eqref{eq:N5-vanishing-phi-zero-moment-proof} in Lemma~\ref{lem:N5-heat-first-moment} and \eqref{eq:N5-full-to-heat}, we obtain
\[
\|\rho(t)-\Theta p_{\kappa,c}(t)\|_{L^p}
=o(t^{-\sigma_p}),\qquad
\left\|m(t)+\frac{c^2\Theta}{\kappa}\nabla p_{\kappa,c}(t)\right\|_{L^p}
=o(t^{-\sigma_p-\frac12})\qquad\text{as }t\to\infty.
\]
This proves \eqref{eq:common-m-mass-asymp}. If \(\Theta\ne0\), the heat-kernel scaling in the proof of Lemma~\ref{lem:N5-heat-mass-asymp} with \(j=0,1\) and the reverse triangle inequality give
\[
\|\rho(t)\|_{L^p}\sim t^{-\sigma_p},\qquad
\|m(t)\|_{L^p}\sim t^{-\sigma_p-\frac12},\qquad\text{as }t\to\infty.
\]
This proves \eqref{eq:N5-nonzero-two-sided}.

\textup{(ii)} Assume in addition that \(\rho_0\in L^{1,1}(\RR^3)\). From \eqref{eq:N5-vanishing-phi-first-moment-proof} and \eqref{eq:N5-full-to-heat}, we obtain
\begin{equation}\label{AMyBEsrho}
\left\|\rho(t)-\Theta p_{\kappa,c}(t,\cdot)
+(b_*\cdot\nabla)p_{\kappa,c}(t,\cdot)\right\|_{L^p}
=o(t^{-\sigma_p-\frac12})\qquad\text{as }t\to\infty,
\end{equation}
and
\begin{align}
&\left\|m(t)+\frac{c^2}{\kappa}\Theta\nabla p_{\kappa,c}(t,\cdot)
-\frac{c^2}{\kappa}(b_*\cdot\nabla)\nabla p_{\kappa,c}(t,\cdot)\right\|_{L^p}\notag\\
&{}\le\left\|m(t)+\frac{c^2}{\kappa}\nabla\phi(t)\right\|_{L^p}
+\frac{c^2}{\kappa}\left\|\nabla\phi(t)-\Theta\nabla p_{\kappa,c}(t,\cdot)
+(b_*\cdot\nabla)\nabla p_{\kappa,c}(t,\cdot)\right\|_{L^p}\label{AMyBEsrm}\\
&{}=o(t^{-\sigma_p-1})\qquad\text{as }t\to\infty.\notag
\end{align}
If \(\Theta=0\) and \(b_*\ne0\), heat-kernel scaling and the reverse triangle inequality applied to \eqref{AMyBEsrho}--\eqref{AMyBEsrm} yield
\[
\|\rho(t)\|_{L^p}\sim t^{-\sigma_p-\frac12},\qquad
\|m(t)\|_{L^p}\sim t^{-\sigma_p-1},\qquad\text{as }t\to\infty.
\]
These prove \eqref{eq:N5-vanishing-two-sided}.

Furthermore, when \(\Theta=0\) and \(b_*=0\), estimates \eqref{AMyBEsrho} and \eqref{AMyBEsrm} give \eqref{eq:N5-double-vanishing-little-o} immediately. This completes the proof of Theorem~\ref{thm:optimal-decay}.
\end{proof}

\noindent{\bf Funding}: The work of Yang is supported partially by National Key R\&D Program of China, grant 2024YFA1013303, the NSF-China grant-12271356, and the Fundamental Research Funds for the Central Universities.

\section{Appendix}\label{app:linear}

We collect the Bessel identities and convolution estimates, followed by the proof of Lemma~\ref{prop:full-radial-kernel-estimatesPr}. The parameters \(\kappa,c>0\) and \(0<\theta<\kappa/2\) are fixed.

\subsection{Bessel functions and convolution estimates}\label{app:kernel-estimates}\label{sec:kernels}

We use the following identities and bounds for $I_\nu$ \cite[Chapter~10]{DLMF10}.

\begin{lemma}\label{lem:bessel}
The following properties hold:
\begin{enumerate}[label=(\roman*)]
\item For all $y\in\RR$,
\[
I_0(y)=\sum_{j=0}^{\infty}\frac{(y/2)^{2j}}{(j!)^2},\qquad
I_1(y)=\sum_{j=0}^{\infty}\frac{(y/2)^{2j+1}}{j!(j+1)!}.
\]
In particular, $I_0(0)=1$, $I_1(0)=0$,
$\displaystyle\lim_{y\to0}\frac{I_1(y)}{y}=\frac12$, and
$\displaystyle\lim_{y\to0}\frac{I_0(y)-2I_1(y)/y}{y^2}=\frac18$.
\item Derivatives:
\[
I_0'(y)=I_1(y),\qquad
I_1'(y)=I_0(y)-\frac{1}{y}I_1(y)\quad (y>0).
\]
\item Large-$y$ asymptotic expansion: for each fixed $\nu\ge0$,
\begin{equation}\label{eq:bessel-asympt}
I_\nu(y)=\frac{\ee^{y}}{\sqrt{2\pi y}}
\left(1-\frac{4\nu^2-1}{8y}+\frac{(4\nu^2-1)(4\nu^2-9)}{128y^2}+O(y^{-3})\right)\quad (y\to\infty).
\end{equation}

In particular, $\abs{I_\nu(y)}\le C_\nu \ee^{y} y^{-1/2}$ and $
\displaystyle I_0(y)-I_1(y)=\frac{\ee^{y}}{\sqrt{2\pi y}}\Big(\frac{1}{2y}+O(y^{-2})\Big)=O(\ee^{y}y^{-3/2})
$ for $y\ge1$.
\end{enumerate}
\end{lemma}

\Needspace{5\baselineskip}
We also recall Young's convolution inequality.

\begin{lemma}\label{lem:young}
Let $f\in L^r(\RR^3)$, $g\in L^q(\RR^3)$, and let $1\le q,p,r\le\infty$ satisfy
\begin{equation}\label{eq:young-index}
1+\frac1p=\frac1q+\frac1r.
\end{equation}
Then $\norm{f*g}_{L^p}\le \norm{f}_{L^r}\norm{g}_{L^q}$.
\end{lemma}

In the applications below, $1\le q\le p<\infty$, and the corresponding index satisfies $1\le r<\infty$.

\begin{lemma}\label{cor:polar-young}
Let $k:(0,\infty)\to\RR$ be measurable and define, for suitable $g$,
\begin{equation}\label{eq:Tk-def}
(T_k g)(x):=\int_0^\infty\int_{\Sphere^2} k(s)\,g(x+s\omega)\,s^2\,\dd\omega\,\dd s.
\end{equation}
Let $1\le q\le p<\infty$ and let $1\le r<\infty$ satisfy \eqref{eq:young-index}.
Then
\begin{equation}\label{eq:polar-young}
\|T_k g\|_{L^p}
\le \Big(4\pi\int_0^\infty |k(s)|^r\,s^2\,\dd s\Big)^{1/r}\|g\|_{L^q}.
\end{equation}
If the integrand in \eqref{eq:Tk-def} is multiplied by a bounded angular factor \(A(\omega)\),
the same bound holds componentwise with an additional factor \(\|A\|_{L^\infty(\Sphere^2)}\)
on the right-hand side of \eqref{eq:polar-young}.
\end{lemma}

\begin{proof}
Set $F(x):=k(|x|)$. Since $F$ is even, the change of variables
$y=s\omega$ gives $T_kg=F*g$. Hence Young's inequality and
\[
\|F\|_{L^r(\RR^3)}^r
=4\pi\int_0^\infty |k(s)|^r s^2\,\dd s
\]
give \eqref{eq:polar-young}. For the angularly weighted version, define
$F_A(y):=k(|y|)A(-y/|y|)$ for $y\ne0$. Then the weighted operator is
$F_A*g$ and
$\|F_A\|_{L^r}\le
\|A\|_{L^\infty(\Sphere^2)}\|F\|_{L^r}$, so the same application of
Young's inequality proves the stated bound.
\end{proof}

The following bounds are used to estimate the time integrals in the nonlinear Duhamel terms.

\begin{lemma}\label{lem:time-convolution}
For all \(t\ge0\), the following estimates hold.
\begin{align}
\int_0^t(1+t-s)^{-a}(1+s)^{-b}\,\dd s
&\lesssim_{a,b}(1+t)^{-\min\{a,b\}},\qquad a,b>1,\label{eq:time-convolution-polynomial}\\
\int_0^t\ee^{-\theta(t-s)}(1+s)^{-b}\,\dd s
&\lesssim_{\theta,b}(1+t)^{-b},\qquad \theta,b>0.\label{eq:time-convolution-exponential}
\end{align}
\end{lemma}

\begin{proof}
Split each integral at \(s=t/2\). For the first integral, the two parts are bounded by
\[
C_{a,b}(1+t)^{-a}\int_0^{t/2}(1+s)^{-b}\,\dd s
+C_{a,b}(1+t)^{-b}\int_0^{t/2}(1+r)^{-a}\,\dd r,
\]
which gives \eqref{eq:time-convolution-polynomial} since \(a,b>1\).
For the second integral, the first part is at most \(t\ee^{-\theta t/2}\), while the second is at most
\(2^b(1+t)^{-b}\int_0^\infty\ee^{-\theta r}\,\dd r\).
Both are bounded by \(C_{\theta,b}(1+t)^{-b}\), proving \eqref{eq:time-convolution-exponential}.
\end{proof}

\subsection{Proof of Lemma~\ref{prop:full-radial-kernel-estimatesPr}}\label{app:radial-kernel-proof}

\begin{proof} Differentiating $y(t,s)$ gives
\[
\partial_t y(t,s)=\frac{\kappa^2t}{4y},\quad
\partial_s y(t,s)=-\frac{\kappa^2s}{4c^2y}.
\]
Substitution into the derivatives of \eqref{eq:K0-I1-over-y-expandedPr} yields
\begin{align}
&\partial_t K_{0,\kappa,c}(t,s)
=
\frac1{4\pi}\ee^{-\frac{\kappa t}{2}}\frac{\kappa^3}{2^3c^3}
\left[- \frac{I_1(y)}{y}
+\frac{\kappa t}{2}\left(\frac{I_0(y)}{y^2}-\frac{2I_1(y)}{y^3}\right)\right],\label{eq:K1-zero-explicit-expandedPr}\\
 \label{eq:X1-K0s-over-s-expanded-proofPr}
& \partial_sK_{0,\kappa,c}(t,s)
=-\frac s{4\pi}\ee^{-\frac{\kappa t}{2}}\frac{\kappa^4}{2^4c^5}
\left[\frac{I_0(y)}{y^2}-\frac{2I_1(y)}{y^3}\right],
\end{align}
and
\begin{align}
&\partial_s^2K_{0,\kappa,c}(t,s)
=\frac{\kappa^4\ee^{-\frac{\kappa t}{2}}}{64\pi c^5}
\Biggl[-\left(\frac{I_0(y)}{y^2}-\frac{2I_1(y)}{y^3}\right)
+\frac{\kappa^2s^2}{4c^2}
\left(\frac{I_1(y)}{y^3}-\frac{4I_0(y)}{y^4}+\frac{8I_1(y)}{y^5}\right)\Biggr],
\label{eq:K0ss-regrouped1}\\
&\partial_{s}\partial_t K_{0,\kappa,c}(t,s)
={}\frac{1}{4\pi}\ee^{-\frac{\kappa t}{2}}\frac{\kappa^5 s}{2^6 c^5}
\biggl[2
\left(\frac{I_0(y)}{y^2}-\frac{2I_1(y)}{y^3}\right)-\kappa t
\left(\frac{I_1(y)}{y^3}-\frac{4I_0(y)}{y^4}+\frac{8I_1(y)}{y^5}\right)\biggr].\label{eq:X1-K1s-five-contributions-expanded1}
\end{align}
The series in Lemma~\ref{lem:bessel}(i) give, for $|y|\le2$,
\begin{equation}\label{eq:bessel-origin-combinations1}
\begin{aligned}
&\frac{I_1(y)}{y}=\frac12+O(y^2), \quad
\frac{I_0(y)}{y^2}-\frac{2I_1(y)}{y^3}=\frac18+O(y^2),\\
& \frac{I_1(y)}{y^3}-\frac{4I_0(y)}{y^4}+\frac{8I_1(y)}{y^5}=\frac1{48}+O(y^2).
\end{aligned}
\end{equation}
For $y\ge1$, \eqref{eq:bessel-asympt} gives
\begin{equation}\label{eq:bessel-I0-refined}
\begin{aligned}
I_0(y)&=\frac{\ee^y}{\sqrt{2\pi y}}
\left(1+\frac1{8y}+\frac9{128y^2}+O(y^{-3})\right),
\\
I_1(y)&=\frac{\ee^y}{\sqrt{2\pi y}}
\left(1-\frac3{8y}-\frac{15}{128y^2}+O(y^{-3})\right).
\end{aligned}
\end{equation}
For $0<\kappa t<3$, we have $0\le s<ct$ on the interior of the cone and $y<2$. Hence \eqref{eq:K0-I1-over-y-expandedPr} and \eqref{eq:K1-zero-explicit-expandedPr}--\eqref{eq:bessel-origin-combinations1} give, for $m_1\le1$ and $\ell_1+m_1\le2$,
\begin{align}\label{operator:K0finitetime}
\left|\partial_{s}^{\ell_1} \partial_t^{m_1}  K_{0,\kappa,c}(t,s)\right|\leq C.
\end{align}
 \eqref{eq:X1-K0s-over-s-expanded-proofPr} and \eqref{eq:bessel-origin-combinations1} give $\lvert\frac1s\partial_s K_{0,\kappa,c}\rvert\le C$, with the quotient extended to $s=0$ by continuity. The radial $L^r$ norm of each kernel is therefore bounded by
\[
 C\left(\int_0^{ct}s^2\dd s\right)^{\frac1r}
 = C\,3^{-\frac1r}c^{\frac3r}t^{\frac3r}.
\]
This proves \eqref{eq:full-radial-zero-main}--\eqref{eq:full-radial-negative-main} for \(0<\kappa t<3\).

\vskip2mm

For $\kappa t\ge3$, following the normalized cutoff in \cite{Nishihara2003}, we define $s_*(t):=ct(\kappa t)^{-\frac13}$
and set
\begin{equation}\label{eq:X123}
X_1=[0,s_*(t)],\qquad
X_2=[s_*(t), ct], \qquad X_3=[ct,\infty).
\end{equation}
This cutoff gives
\[
\kappa t\alpha^4\le(\kappa t)^{-\frac13}\quad(s\in X_1),
\qquad
\kappa t\alpha^2\ge(\kappa t)^{\frac13}\quad(s\in X_2).
\]
\noindent Case 1. $s\in X_1$. Since $0\le\alpha\le(\kappa t)^{-\frac13}$, we have
\[
 y=\frac{\kappa t}{2}\sqrt{1-\alpha^2}
 \ge \frac{(\kappa t)^{\frac23}}{2}\sqrt{(\kappa t)^{\frac23}-1}>1,
 \qquad y\ge\frac{\kappa t}{2}\sqrt{1-3^{-\frac23}} .
\]
Substituting \eqref{eq:bessel-I0-refined} into the kernel formulas gives, for $y\geq 1$,
\begin{equation}\label{eq:K0-I1-over-y-expanded}
\begin{aligned}
K_{0,\kappa,c}(t,s)
=\frac1{4\pi}\ee^{-\frac{\kappa t}{2}}\frac{\kappa^2}{4c^3}
\frac{\ee^y}{\sqrt{2\pi}y^{\frac32}}
\left(1-\frac3{8y}-\frac{15}{128y^2}+O(\frac{1}{y^3})\right),
\end{aligned}
\end{equation}
\begin{equation}\label{eq:K1-zero-explicit-expandedPr1}
\begin{aligned}
 \partial_t K_{0,\kappa,c}(t,s)
=&\frac1{4\pi}\ee^{-\frac{\kappa t}{2}}\frac{\kappa^2}{4c^3}
\frac{e^y}{\sqrt{2 \pi }y^{\frac32}} \left[ \left(\frac{3\kappa}{16y}-\frac{15\kappa^2t}{32y^2}\right)+\left(-\frac{\kappa}{2}+\frac{\kappa^2t}{4y}\right) \right.\\
&\left. +\frac{15\kappa(7\kappa t+2y)}{512y^3}+O(y^{-3})\right],\\
 \partial_sK_{0,\kappa,c}(t,s) = & -s \frac1{4\pi}\ee^{-\frac{\kappa t}{2}}\frac{\kappa^4}{16c^5}
\frac{e^y}{\sqrt{2 \pi }y^{\frac52}} \left(1-\frac{15}{8y}+\frac{105}{128y^2}+O(\frac{1}{y^3}) \right),
\end{aligned}
\end{equation}
and
\begin{equation}\label{eq:K0ss-regrouped}
\begin{aligned}
& \partial_s^2K_{0,\kappa,c}(t,s)
=- \frac{\kappa^4\ee^{-\frac{\kappa t}{2}}}{64\pi c^5}\frac{e^y}{\sqrt{2 \pi }y^{\frac52}} \Biggl[\left(1-\frac{15}{8y}+\frac{105}{128y^2}+O(\frac{1}{y^3}) \right)\\
&\qquad\hspace{2cm}
-\frac{\kappa^2s^2}{4c^2y}
\left(1-\frac{35}{8y}+\frac{945}{128y^2}+O(\frac{1}{y^3}) \right)\Biggr],\\
&\partial_s\partial_t K_{0,\kappa,c}(t,s)
={}\frac{1}{4\pi}\ee^{-\frac{\kappa t}{2}}\frac{\kappa^5 }{2^6c^5}
\frac{s e^y}{\sqrt{2\pi}\,y^{\frac52}}
\biggl[\left(-\frac{15}{4y}+\frac{35\kappa t}{8y^2}\right)
+\left(2-\frac{\kappa t}{y}\right)\\*
&\qquad\hspace{2cm}
+\frac{105}{64y^2}-\frac{945\kappa t}{128y^3}+O(y^{-3})\biggr].
\end{aligned}
\end{equation}
The exponential factor could be rewritten as
\begin{equation}\label{eq:X1-heat-normalization-main1}
\ee^{-\frac{\kappa t}{2}}\ee^y
= \exp\left[-\frac{\kappa t}{2}\left(1-\sqrt{1-\alpha^2}-\frac{\alpha^2}{2}\right)\right] \ee^{ -\frac{\kappa s^2}{4c^2 t}}=:\Delta \ee^{ -\frac{\kappa s^2}{4c^2 t}} .
\end{equation}
Since $
\frac{\alpha^4}{8} \leq 1-\sqrt{1-\alpha^2}-\frac{\alpha^2}{2}
=\frac{\alpha^4}{2(1+\sqrt{1-\alpha^2})^2}\leq \frac{\alpha^4}{2}
$, we have
\begin{align}\label{eq:X1-normalization-error-main}
|\Delta | \leq 1, \quad  |\Delta-1| \leq  \frac{\kappa t}{4} \alpha^4.
 \end{align}
On $X_1$, $y\sim t$, $\sqrt{1-\alpha^2}\ge\sqrt{1-3^{-\frac23}}$, and
\[
\begin{aligned}
-\frac{\kappa}{2}+\frac{\kappa^2t}{4y}
 &=\frac{\kappa}{2}\bigl((1-\alpha^2)^{-\frac12}-1\bigr)
 =\frac{\kappa\alpha^2}{2\sqrt{1-\alpha^2}(1+\sqrt{1-\alpha^2})}=O(\alpha^2),\\
2-\frac{\kappa t}{y}&=2\bigl(1-(1-\alpha^2)^{-\frac12}\bigr)
 =-\frac{2\alpha^2}{\sqrt{1-\alpha^2}(1+\sqrt{1-\alpha^2})}=O(\alpha^2).
\end{aligned}
\]
Using \eqref{eq:K0-I1-over-y-expanded}--\eqref{eq:X1-normalization-error-main}, we obtain
\[
\begin{aligned}
|K_{0,\kappa,c}|&\lesssim t^{-\frac32}\ee^{-\frac{\kappa s^2}{4c^2t}},\qquad\quad\qquad\,
|\partial_tK_{0,\kappa,c}|\lesssim t^{-\frac52}\left(1+\frac{s^2}{t}\right)\ee^{-\frac{\kappa s^2}{4c^2t}},\\
|\partial_sK_{0,\kappa,c}|&\lesssim t^{-2}\frac{s}{\sqrt t}\ee^{-\frac{\kappa s^2}{4c^2t}},\qquad\qquad\,
\left| s^{-1}\partial_sK_{0,\kappa,c}\right|\lesssim t^{-\frac52}\ee^{-\frac{\kappa s^2}{4c^2t}},\\
|\partial_s^2K_{0,\kappa,c}|&\lesssim t^{-\frac52}\left(1+\frac{s^2}{t}\right)\ee^{-\frac{\kappa s^2}{4c^2t}},\quad
|\partial_s\partial_tK_{0,\kappa,c}|\lesssim t^{-3}\frac{s}{\sqrt t}\left(1+\frac{s^2}{t}\right)\ee^{-\frac{\kappa s^2}{4c^2t}}.
\end{aligned}
\]
Since $\left(\frac{s}{\sqrt t}\right)^n\ee^{-\frac{\kappa s^2}{4c^2t}}\le C_n\ee^{-\frac{\kappa s^2}{8c^2t}}$ for $n\ge0$, we obtain, for the above pairs $(\ell_1,m_1)$,
\begin{equation}\label{operator:K0infinitetime}
\left|\partial_s^{\ell_1}\partial_t^{m_1} K_{0,\kappa,c}(t,s)\right|
\le C t^{-\frac{3+\ell_1}{2}-m_1}\ee^{-\frac{\kappa s^2}{8c^2t}},\qquad s\in X_1.
\end{equation}
\vskip1mm
\noindent Case 2. $s\in X_2$. For $s<ct$, we have $(\kappa t)^{-\frac13} \leq \alpha <1$. By  \eqref{eq:bessel-origin-combinations1} and \eqref{eq:bessel-I0-refined}, for all \(y\ge0\), one has
\begin{align}\label{estimateinX2}
\left|\frac{I_1(y)}{y}\right|
+\left|\frac{I_0(y)}{y^2}-\frac{2I_1(y)}{y^3}\right|+\left|\frac{I_1(y)}{y^3}-\frac{4I_0(y)}{y^4}+\frac{8I_1(y)}{y^5} \right|
\le C\ee^y.
\end{align}
Moreover,
\begin{equation*}
\frac{\kappa t}{2}-y(t,s)
=\frac{\kappa t\alpha^2}{2(1+\sqrt{1-\alpha^2})}
\ge\frac{\kappa t\alpha^2}{4}
\ge\frac{(\kappa t)^{1/3}}4.
\end{equation*}
Combining \eqref{eq:K0-I1-over-y-expandedPr} and \eqref{eq:K1-zero-explicit-expandedPr}--\eqref{eq:X1-K1s-five-contributions-expanded1} with \eqref{estimateinX2}, we obtain
\begin{equation}\label{operator:K0infinitetimeX2}
\left|\partial_s^{\ell_1}\partial_t^{m_1} K_{0,\kappa,c}(t,s)\right|
\le C(1+t)^2\ee^{-\frac{\kappa t}{2}+y}\le C(1+t)^2\ee^{-\frac{(\kappa t)^{1/3}}{4}}.
\end{equation}
Since $s\ge s_*(t)=\frac c\kappa(\kappa t)^{\frac23}\ge\frac{3^{\frac23}c}{\kappa}$ on $X_2$, \eqref{operator:K0infinitetimeX2} gives
\[
\left|s^{-1}\partial_sK_{0,\kappa,c}(t,s)\right|
\lesssim (1+t)^2\ee^{-\frac{(\kappa t)^{1/3}}{4}}.
\]
\noindent Case 3. $s\in X_3$. By the zero-extension convention following \eqref{eq:K0-kc}, the kernels and the quotient vanish.

Thus, for $\kappa t\ge3$, one obtains
\[
\begin{aligned}
\left\|\partial_s^{\ell_1}\partial_t^{m_1} K_{0,\kappa,c}\right\|_{L^r([0,+\infty),s^2\dd s)}
& \lesssim \left\|\partial_s^{\ell_1}\partial_t^{m_1} K_{0,\kappa,c}\right\|_{L^r(X_1,s^2\dd s)}+\left\|\partial_s^{\ell_1}\partial_t^{m_1} K_{0,\kappa,c}\right\|_{L^r(X_2,s^2\dd s)} \\
& \lesssim t^{-\frac{3+\ell_1}{2}-m_1}
 \left(\int_0^\infty \ee^{-\frac{r\kappa s^2}{8c^2t}}s^2\dd s\right)^{\frac1r}+(1+t)^2t^{\frac3r}\ee^{-\frac{(\kappa t)^{1/3}}{4}}\\
& \lesssim t^{-\frac{3+\ell_1}{2}-m_1+\frac{3}{2r}},\\
\left\|s^{-1}\partial_sK_{0,\kappa,c}\right\|_{L^r([0,+\infty),s^2\dd s)}
&\lesssim  \left\|s^{-1}\partial_sK_{0,\kappa,c}\right\|_{L^r(X_1,s^2\dd s)}+\left\|s^{-1}\partial_sK_{0,\kappa,c}\right\|_{L^r(X_2,s^2\dd s)} \\
&\lesssim  t^{-\frac52}
 \left(\int_0^\infty \ee^{-\frac{r\kappa s^2}{4c^2t}}s^2\dd s\right)^{\frac1r}+(1+t)^2t^{\frac3r}\ee^{-\frac{(\kappa t)^{1/3}}{4}}\\
& \lesssim t^{-\frac52+\frac{3}{2r}}.
\end{aligned}
\]
Together with the bounds for $0<\kappa t<3$, the estimates \eqref{eq:full-radial-zero-main}--\eqref{eq:full-radial-negative-main} are valid for all $t>0$.
\vspace{2mm}

We next check the difference between the kernel $K_{0,\kappa,c}$ and the scaled heat kernel $\kappa^{-1}p_{\kappa,c}$ when {$\ell_2+m_2\le1$} and $t \gg 1$ such that $\kappa t \geq 3$.

\noindent Case 1. $s\in X_1$. By \eqref{eq:X1-heat-normalization-main1} and $y=\frac{\kappa t}{2}\sqrt{1-\alpha^2}$, we obtain
\[
\begin{aligned}
\frac{\kappa^2}{16\pi c^3}\frac{\ee^{-\frac{\kappa t}{2}+y}}{\sqrt{2\pi}\,y^{\frac32}}
 =\kappa^{-1}p_{\kappa,c}(1-\alpha^2)^{-\frac34}\Delta, \qquad
\frac{\kappa^4}{64\pi c^5}\frac{\ee^{-\frac{\kappa t}{2}+y}}{\sqrt{2\pi}\,y^{\frac52}}
 =\frac{p_{\kappa,c}}{2c^2t}(1-\alpha^2)^{-\frac54}\Delta.
\end{aligned}
\]

When $\ell_2=m_2=0$, \eqref{eq:K0-I1-over-y-expanded} gives
\begin{equation}\label{eq:K0-leading-factor}
\begin{aligned}
K_{0,\kappa,c}-\kappa^{-1}p_{\kappa,c}
={}&\kappa^{-1}p_{\kappa,c}\big[(1-\alpha^2)^{-\frac34}\Delta-1\big]\\
&+\kappa^{-1}p_{\kappa,c}(1-\alpha^2)^{-\frac34}\Delta
 \left(-\frac{3}{8y}-\frac{15}{128y^2}+O(y^{-3})\right).
\end{aligned}
\end{equation}
For fixed $\gamma\in\mathbb R$, the mean value theorem gives $|(1-\alpha^2)^{-\gamma}-1|\le C_\gamma\alpha^2$ on $X_1$. Thus \eqref{eq:X1-normalization-error-main} yields
\[
\big|(1-\alpha^2)^{-\gamma}\Delta-1\big|
\le \big|(1-\alpha^2)^{-\gamma}-1\big|\,|\Delta|+|\Delta-1|
\le C_\gamma\big(\alpha^2+\kappa t\alpha^4\big).
\]
Taking $\gamma=\frac34$ and using $y\sim t$ in \eqref{eq:K0-leading-factor}, we obtain
\begin{equation}\label{eq:X1-K0-zero-expanded}
\begin{aligned}
\left|K_{0,\kappa,c}-\kappa^{-1}p_{\kappa,c}\right|
\lesssim p_{\kappa,c}\left(\frac1t+\alpha^2+\kappa t\alpha^4\right)
\lesssim t^{-\frac52}\left(1+\frac{s^2}{t}+\frac{s^4}{t^2}\right)
\ee^{-\frac{\kappa s^2}{4c^2t}}.
\end{aligned}
\end{equation}

For $(\ell_2,m_2)=(0,1)$, we use the following identities.
\begin{equation*}
\begin{aligned}
&\frac{3\kappa}{16 y}-\frac{15\kappa^2 t}{32y^2}=-\frac{3}{2t}-\frac{3\alpha^2(5+4\sqrt{1-\alpha^2})}{8t(1-\alpha^2)(\sqrt{1-\alpha^2}+1)}, \\
&-\frac{\kappa}{2}+\frac{\kappa^2t}{4y}= \frac{\kappa s^2}{4c^2t^2} +\frac{\kappa \alpha^4 (2+\sqrt{1-\alpha^2})}{4\sqrt{1-\alpha^2}(\sqrt{1-\alpha^2}+1)^2}.
\end{aligned}
\end{equation*}
Substituting these identities into \eqref{eq:K1-zero-explicit-expandedPr1} and using $\kappa^{-1}\partial_t p_{\kappa,c}=\kappa^{-1}p_{\kappa,c}\left(-\dfrac{3}{2t}+\dfrac{\kappa s^2}{4c^2t^2}\right)$, we obtain
\[
\begin{aligned}
\partial_t K_{0,\kappa,c}-\kappa^{-1}\partial_t p_{\kappa,c}
={}&\kappa^{-1}p_{\kappa,c}\left(-\frac{3}{2t}+\frac{\kappa s^2}{4c^2t^2}\right)
 \big[(1-\alpha^2)^{-\frac34}\Delta-1\big]\\
&+\kappa^{-1}p_{\kappa,c}(1-\alpha^2)^{-\frac34}\Delta
 \Bigg[-\frac{3\alpha^2(5+4\sqrt{1-\alpha^2})}{8t(1-\alpha^2)(1+\sqrt{1-\alpha^2})}\\
&\hspace{5mm}+\frac{\kappa\alpha^4(2+\sqrt{1-\alpha^2})}
 {4\sqrt{1-\alpha^2}(1+\sqrt{1-\alpha^2})^2}
 +\frac{15\kappa(7\kappa t+2y)}{512y^3}+O(y^{-3})\Bigg].
\end{aligned}
\]
Using the bound following \eqref{eq:K0-leading-factor} with $\gamma=\frac34$ and $y\sim t$, we obtain
\begin{equation}\label{eq:X1-K1-zero-expanded}
\begin{aligned}
\left|\partial_t(K_{0,\kappa,c}-\kappa^{-1}p_{\kappa,c})\right|
&\lesssim p_{\kappa,c}\left[
 \left(\frac1t+\frac{s^2}{t^2}\right)(\alpha^2+\kappa t\alpha^4)
 +\frac{\alpha^2}{t}+\alpha^4+\frac1{t^2}\right]\\
&\lesssim t^{-\frac72}\left(1+\frac{s^2}{t}+\frac{s^4}{t^2}+\frac{s^6}{t^3}\right)
\ee^{-\frac{\kappa s^2}{4c^2t}}.
\end{aligned}
\end{equation}

For $(\ell_2,m_2)=(1,0)$, since $\kappa^{-1}\partial_s p_{\kappa,c}=-\dfrac{s p_{\kappa,c}}{2c^2t}$, the second identity in \eqref{eq:K1-zero-explicit-expandedPr1} gives
\[
\begin{aligned}
\partial_sK_{0,\kappa,c}-\kappa^{-1}\partial_s p_{\kappa,c}
={}&-\frac{s p_{\kappa,c}}{2c^2t}\big[(1-\alpha^2)^{-\frac54}\Delta-1\big]\\
&-\frac{s p_{\kappa,c}}{2c^2t}(1-\alpha^2)^{-\frac54}\Delta
 \left(-\frac{15}{8y}+\frac{105}{128y^2}+O(y^{-3})\right).
\end{aligned}
\]
Taking $\gamma=\frac54$ and using $y\sim t$, we obtain
\begin{equation}\label{eq:X1-K0-tang-expanded}
\begin{aligned}
\left|\partial_s(K_{0,\kappa,c}-\kappa^{-1}p_{\kappa,c})\right|
&\lesssim \frac{s}{t}p_{\kappa,c}\left(\alpha^2+\kappa t\alpha^4+\frac1t\right)\\
&\lesssim t^{-3}\frac{s}{\sqrt t}\left(1+\frac{s^2}{t}+\frac{s^4}{t^2}\right)
\ee^{-\frac{\kappa s^2}{4c^2t}}.
\end{aligned}
\end{equation}

In conclusion, for $\ell_2+m_2\le1$, \eqref{eq:X1-K0-zero-expanded}--\eqref{eq:X1-K0-tang-expanded} give
\begin{equation}\label{operator:K0infinitetimeX1D}
\left|\partial_s^{\ell_2}\partial_t^{m_2}(K_{0,\kappa,c}-\kappa^{-1}p_{\kappa,c})(t,s)\right|
\lesssim t^{-\frac{5+\ell_2}{2}-m_2}\ee^{-\frac{\kappa s^2}{8c^2t}},\qquad s\in X_1.
\end{equation}

\noindent Case 2. $s\in X_2$. Since $s_*(t)\le s\le ct$ and $t \gg 1$, differentiating the heat kernel gives
\[
\begin{aligned}
\left|\partial_s^{\ell_2}\partial_t^{m_2} p_{\kappa,c}(t,s)\right|
&\lesssim t^{-\frac{3+\ell_2}{2}-m_2}\left(1+\frac{s}{\sqrt t}\right)^{\ell_2+2m_2}
  \ee^{-\frac{\kappa s^2}{4c^2t}}\\
&\lesssim t^{-3/2}\ee^{-\frac{(\kappa t)^{1/3}}{4}}.
\end{aligned}
\]
Together with \eqref{operator:K0infinitetimeX2}, this yields
\begin{equation}\label{operator:K0differenceX2}
\left|\partial_s^{\ell_2}\partial_t^{m_2}(K_{0,\kappa,c}-\kappa^{-1}p_{\kappa,c})(t,s)\right|
\le C(1+t)^2\ee^{-\frac{(\kappa t)^{1/3}}{4}}.
\end{equation}

\noindent Case 3. $s\in X_3$. The interior kernel vanishes outside the light cone, and $s\ge ct$ gives
$\ee^{-\frac{\kappa s^2}{4c^2t}}\le\ee^{-\frac{\kappa t}{8}}\ee^{-\frac{\kappa s^2}{8c^2t}}$. The heat-kernel derivatives therefore give
\begin{equation}\label{operator:K0infinitetimeX3}
\left|\partial_s^{\ell_2}\partial_t^{m_2}(K_{0,\kappa,c}-\kappa^{-1}p_{\kappa,c})(t,s)\right|
\le Ct^{-\frac{3+\ell_2}{2}-m_2}\left(1+\frac{s}{\sqrt t}\right)^{\ell_2+2m_2}
\ee^{-\frac{\kappa t}{8}}\ee^{-\frac{\kappa s^2}{8c^2t}}.
\end{equation}

For the radial \(L^r\) estimates, we use
\[
\left(\int_0^\infty\left(1+\frac{s}{\sqrt t}\right)^{(\ell_2+2m_2)r}\ee^{-\frac{\kappa r s^2}{8c^2t}}s^2\dd s\right)^{\frac1r}
=C_r t^{\frac{3}{2r}},\qquad \left(\int_{X_2}s^2\dd s\right)^{\frac1r}\le C_rt^{\frac3r}.
\]
Combining these bounds with \eqref{operator:K0infinitetimeX1D}--\eqref{operator:K0infinitetimeX3} gives
\begin{align*}
& \left\|\partial_s^{\ell_2}\partial_t^{m_2}(K_{0,\kappa,c}-\kappa^{-1}p_{\kappa,c})\right\|_{L^r([0,+\infty),s^2\dd s)}\\ & \leq \left\|\partial_s^{\ell_2}\partial_t^{m_2}(K_{0,\kappa,c}-\kappa^{-1}p_{\kappa,c})\right\|_{L^r(X_1,s^2\dd s)}+\left\|\partial_s^{\ell_2}\partial_t^{m_2}(K_{0,\kappa,c}-\kappa^{-1}p_{\kappa,c})\right\|_{L^r(X_2,s^2\dd s)}\\
& \hspace{5mm}+\left\|\partial_s^{\ell_2}\partial_t^{m_2}(K_{0,\kappa,c}-\kappa^{-1}p_{\kappa,c})\right\|_{L^r( X_3,s^2\dd s)}\\
&\lesssim t^{-\frac{5+\ell_2}{2}-m_2+\frac{3}{2r}}
 +(1+t)^2 t^{\frac3r}\ee^{-\frac{(\kappa t)^{1/3}}{4}}
 +t^{-\frac{3+\ell_2}{2}-m_2+\frac{3}{2r}}\ee^{-\frac{\kappa t}{8}}\\
&\lesssim t^{-\frac{5+\ell_2}{2}-m_2+\frac{3}{2r}}.
\end{align*}
This gives \eqref{eq:full-radial-zero-mainDifference} and completes the proof of Lemma~\ref{prop:full-radial-kernel-estimatesPr}.
\end{proof}

\end{document}